\documentclass[12pt,a4paper]{article}
\usepackage[utf8]{inputenc}
\usepackage[T1]{fontenc}
\usepackage{lmodern}
\usepackage[a4paper,margin=2.5cm,headheight=15pt]{geometry}
\usepackage{amsmath,amssymb,amsthm,mathtools}
\usepackage{enumitem}
\usepackage{booktabs}
\usepackage{xcolor}
\usepackage{fancyhdr}
\usepackage{xurl}
\usepackage[colorlinks=true,linkcolor=blue!45!black,citecolor=green!35!black,urlcolor=blue!55!black]{hyperref}

\usepackage[
  backend=biber,
  style=numeric,
  sorting=nyt,
  giveninits=true,
  doi=true,
  url=false,
  isbn=false
]{biblatex}
\AtBeginBibliography{\small}

\AtBeginDocument{%
  \setlength{\abovedisplayskip}{10pt plus 2pt minus 3pt}%
  \setlength{\belowdisplayskip}{10pt plus 2pt minus 3pt}}
\SetEnumitemKey{stmt}{leftmargin=*,widest=iii,labelsep=0.6em,topsep=3pt,itemsep=3pt,parsep=0pt}

\newtheorem{theorem}{Theorem}[section]
\newtheorem{proposition}[theorem]{Proposition}
\newtheorem{lemma}[theorem]{Lemma}
\newtheorem{corollary}[theorem]{Corollary}
\theoremstyle{definition}
\newtheorem{definition}[theorem]{Definition}
\newtheorem{question}[theorem]{Question}
\theoremstyle{remark}
\newtheorem{remark}[theorem]{Remark}
\newtheorem{example}[theorem]{Example}

\newcommand{\cX}{\mathcal{X}}
\newcommand{\tX}{\widehat{\mathcal{X}}}
\newcommand{\cW}{\mathcal{W}}
\newcommand{\cE}{\mathcal{D}}
\newcommand{\C}{\mathbb{C}}
\newcommand{\Z}{\mathbb{Z}}
\newcommand{\PP}{\mathbb{P}}
\newcommand{\A}{\mathbb{A}}
\newcommand{\HCR}{H_{\mathrm{CR}}}
\newcommand{\Sing}{\operatorname{Sing}}
\newcommand{\Bl}{\operatorname{Bl}}
\newcommand{\age}{\operatorname{age}}
\newcommand{\vdim}{\operatorname{vdim}}
\newcommand{\disc}{\operatorname{disc}}
\newcommand{\pt}{\mathrm{pt}}
\newcommand{\mix}{\mathrm{mix}}
\newcommand{\qu}{/\!\!/}
\newcommand{\la}{\langle}
\newcommand{\ra}{\rangle}

\begin{document}
\thispagestyle{plain}

\begin{center}
{\LARGE\bfseries Semisimple orbifold quantum cohomology and blow-ups at smooth points\par}
\vspace{2.2em}
{\large Alex Junior Gomez Saltachin\par}
\vspace{1em}
{\small Departamento de Matem\'atica, Pontif\'icia Universidade Cat\'olica do Rio de Janeiro\\
Rua Marqu\^es de S\~ao Vicente, 225, Rio de Janeiro, RJ 22451-900, Brazil\\
\href{mailto:alex.gomez@pucp.edu.pe}{alex.gomez@pucp.edu.pe}\par}
\end{center}
\vspace{1em}

\begin{abstract}
We prove that generic semisimplicity of the $(p,p)$-part of orbifold quantum cohomology is
preserved under blow-ups at smooth points of normal projective surfaces with quotient
singularities, extending a theorem of Bayer. The proof uses degeneration to the normal cone to
compare Gromov--Witten invariants, including those with twisted insertions. As an application,
we establish generic semisimplicity for smooth-point blow-ups of projective toric surfaces with
quotient singularities. This includes three cascades of log del Pezzo surfaces with
$\tfrac13(1,1)$ singularities, among them the degree-ten hypersurfaces
$X_{10}\subset\PP(1,2,3,5)$.
\end{abstract}



\section{Introduction}

Bayer \cite{Bayer} proved that generic semisimplicity of quantum cohomology is preserved under
blowing up points of a smooth projective variety. His proof combines formulas for
Gromov--Witten invariants of blow-ups, due to Gathmann \cite{Gathmann} and Hu \cite{Hu}, with a
degeneration of the quantum product in which the exceptional classes contribute an additional
semisimple factor. The theorem was a test of Dubrovin's conjecture \cite{Dubrovin} relating
semisimplicity of quantum cohomology to the existence of a full exceptional collection in the
derived category. Since blow-ups of points are rarely Fano, the relevant formulation is the
modified one of \cite{BayerManin,Bayer}, which drops the Fano hypothesis and concerns the
$(p,p)$-part of cohomology.

We establish an analogue for canonical stacks of surfaces with quotient singularities. Let $X$
be a normal projective surface over $\C$ with quotient singularities, and let $\cX$ be its
canonical stack, the smooth Deligne--Mumford stack whose coarse moduli space is $X$. Its quantum
cohomology lives on Chen--Ruan cohomology and is defined by the Gromov--Witten theory of twisted
stable maps \cite{AGV}.

\begin{theorem}[Blow-ups at smooth points]\label{thm:introA}
Let $\widehat X\to X$ be the blow-up at finitely many smooth points. If the $(p,p)$-part of the
genus-zero orbifold quantum cohomology of $\cX$ is generically semisimple, then the same holds
for the canonical stack of $\widehat X$.
\end{theorem}

Here generic semisimplicity means that the formal spectral cover is generically unramified, in
the sense of Bayer (\hyperref[def:ss]{Definition~\ref*{def:ss}}). No positivity assumption on the anticanonical
divisor is imposed.

Blowing up a smooth point leaves the twisted sectors unchanged and adds one exceptional curve
$D$ of self-intersection $-1$, so that $\HCR^\bullet(\tX)$ splits as $\HCR^\bullet(\cX)\oplus\C D$
(\hyperref[thm:splitting]{Theorem~\ref*{thm:splitting}}). The corresponding statement fails for blow-ups at stacky points
(\hyperref[ex:stacky]{Example~\ref*{ex:stacky}}).

The essential issue is the behavior of orbifold Gromov--Witten invariants under the blow-up.
Stable maps may meet the quotient singularities, and the comparison and vanishing statements
behind Bayer's argument are needed for arbitrary Chen--Ruan insertions. Such insertions are not
generated by ordinary divisor classes, so an argument by reconstruction from divisors does not
by itself give them.

We obtain both statements by degeneration to the normal cone, using the
degeneration formula of Abramovich--Fantechi \cite{AF}. The local components of the special
fibers are the ordinary surfaces $\mathbb F_1$ and $\PP^2$, which lie in the locus of trivial
stabilizers. A dimension count there shows that only simple fibers of $\mathbb F_1$ contribute,
and no curve in $\PP^2$. The orbifold structure is confined to the relative theory of the
component containing the quotient singularities, which is the same in the two degenerations.

For the statement let $\pi\colon\tX\to\cX$ be the blow-up at a smooth point, $D$ the exceptional
curve and $e\in H_2$ its class, and write curve classes of the blow-up as $\pi^!\beta+d\,e$.

\begin{theorem}[Comparison and vanishing]\label{thm:introGW}
Let $\beta$ be a nonzero curve class of $X$ and let $\alpha_1,\dots,\alpha_n$ be classes in
$\HCR^\bullet(\cX)$, twisted or not. Then the invariants satisfy
\[
\la\alpha_1,\dots,\alpha_n\ra^{\tX}_{0,\pi^!\beta}=\la\alpha_1,\dots,\alpha_n\ra^{\cX}_{0,\beta},
\qquad
\la\alpha_1,\dots,\alpha_n\ra^{\tX}_{0,\pi^!\beta+d\,e}=0\ \text{ for }d>0 .
\]
\end{theorem}

The comparison formula is a case of results of Chen--Du \cite[Theorem~1.8]{CD} and He--Hu
\cite{HeHu}. The vanishing extends the corresponding statement for smooth blow-ups, due to
Gathmann \cite{Gathmann}, to orbifold targets with arbitrary twisted insertions.

Given these two statements, the quantum product of the blow-up degenerates as in Bayer's
proof. Let $F_\cX$ be the coefficient ring of the quantum product of $\cX$ and let $Q$ be the
inverse of the Novikov monomial of the exceptional class, corrected by the coordinate of $D$.
The structure constants of $\tX$ are Laurent series in $Q$ with a simple pole, and the lattice
$M$ spanned over $F_\cX[[Q]]$ by the inherited classes and $\varepsilon=QD$ is closed under the
product, with
\[
M/QM\;\cong\;F_\cX\,\varepsilon\times\bigl(\HCR^{pp}(\cX)\otimes F_\cX,\circ_\cX\bigr),
\]
where the second factor is the $(p,p)$-orbifold quantum cohomology of $\cX$
(\hyperref[prop:limit]{Proposition~\ref*{prop:limit}}). The exceptional curve thus contributes one idempotent in the
limit $Q\to0$, the discriminant of $M$ reduces to that of $\cX$, and semisimplicity of $\cX$
passes to $\tX$.

The application concerns rational surfaces with quotient singularities, and in particular log
del Pezzo surfaces. The minimal resolution $\widetilde X$ of such a surface is a smooth rational
surface and has a full exceptional collection of line bundles \cite{Orlov,HP}. By the theorem
of Ishii and Ueda \cite[Theorems~1.3 and~1.4]{IU}, the derived category of the canonical stack
of a surface with quotient singularities has a semiorthogonal decomposition into the derived
category of $\widetilde X$ and an exceptional collection whose length is the number of
non-special irreducible representations of the local groups. Hence the canonical stack of a
rational surface with quotient singularities has a full exceptional collection
\cite[Remark~4.3]{GR}, \cite{DerCat}, of length the dimension of Chen--Ruan cohomology
(\hyperref[rem:fec]{Remark~\ref*{rem:fec}}). This suggests the following orbifold version of the qualitative
Dubrovin question.

\begin{question}
Is the big orbifold quantum cohomology of the canonical stack of every rational projective
surface with quotient singularities generically semisimple?
\end{question}

\hyperref[thm:introA]{Theorem~\ref*{thm:introA}} reduces the question, by successive contractions of floating
$(-1)$-curves, that is, smooth rational curves of self-intersection $-1$ in the smooth locus,
to surfaces admitting no such contraction.

This is the structure by which log del Pezzo
surfaces are classified: families are organized into \emph{cascades}, in which the members are
obtained from a few starting surfaces by blowing up smooth points. Cascades go back to Reid and
Suzuki \cite{RS}. Corti and Heuberger \cite{CH} classify the del Pezzo surfaces with
$\tfrac13(1,1)$ points into six cascades, Cavey and Prince \cite{CP} show that all but one of
the families of del Pezzo surfaces with a single $\tfrac1k(1,1)$ point are blow-ups of
$\PP(1,1,k)$ at smooth points, and Miura \cite{Miura} classifies the del Pezzo surfaces with
$\tfrac13(1,1)$ and $\tfrac14(1,1)$ points and no floating $(-1)$-curves.

For the Corti--Heuberger classification we use the notation of \cite{DerCat}: $X_{k,d}$ is the
index-one deformation family with $k$ singular points and $K_X^2=d$, and $Z_k$ is the rigid
starting surface of the $k$-th cascade, with canonical stack $\mathcal Z_k$. Every $X\in X_{k,d}$
is the blow-up of $Z_k$ at $s=K_{Z_k}^2-d$ distinct smooth points \cite[Corollary~8]{CH}, and
$Z_1=S_{1,25/3}=\PP(1,1,3)$.

\begin{corollary}[Semisimplicity along cascades]\label{cor:intro}\leavevmode
\begin{enumerate}[label=\textup{(\roman*)},stmt]
\item Let $a,b,c$ be pairwise coprime positive integers and let $X$ be obtained from the
weighted projective plane $\PP(a,b,c)$ by $s\ge0$ successive blow-ups at smooth points. Then the
big orbifold quantum cohomology of the canonical stack of $X$ is generically semisimple.
\item Let $X\in X_{k,d}$. If the big orbifold quantum cohomology of $\mathcal Z_k$ is generically
semisimple, then so is that of the canonical stack of $X$.
\item If $Y$ is a projective toric surface with quotient singularities and $X$ is obtained from
$Y$ by $s\ge0$ successive blow-ups at smooth points, then the big orbifold quantum cohomology of
the canonical stack of $X$ is generically semisimple. In particular this holds for every
$X\in X_{k,d}$ with $k\in\{1,3,6\}$.
\end{enumerate}
\end{corollary}

The base case of (i) is the small quantum cohomology of the weighted projective stack, which is
semisimple by the computation of Coates--Corti--Lee--Tseng \cite{CCLT}
(\hyperref[prop:wps]{Proposition~\ref*{prop:wps}}). The base case of (iii) is the theorem of Gonz\'alez and Woodward
\cite[Corollary~4.20]{GW} that the quantum cohomology of a proper toric orbifold is semisimple
for generic symplectic classes. \hyperref[sec:application]{Section~\ref*{sec:application}} supplies the presentation of the
canonical stack as a torus quotient and the passage from a point over the Novikov field to the
formal setting (\hyperref[prop:toric]{Proposition~\ref*{prop:toric}}).

The points need not be general and $s$ is arbitrary. The corollary concerns the big quantum
cohomology, not the small quantum cohomology of the blow-ups. Part (i) applies to $\PP(1,1,k)$ and so, by \cite{CP}, to all but
one of the families of del Pezzo surfaces with a single $\tfrac1k(1,1)$ point.
\hyperref[tab:cascade]{Table~\ref*{tab:cascade}} lists the case $k=3$, the one-point cascade of \cite{CH}, which ends with
the family containing the quasismooth hypersurfaces $X_{10}\subset\PP(1,2,3,5)$.

\begin{table}[ht]
\centering
\begin{tabular}{cccc}
\toprule
$s$ & \textit{family} & $K_X^2$ & $\dim\HCR^\bullet(\cX)$\\
\midrule
$0$ & $Z_1=S_{1,25/3}=\PP(1,1,3)$ & $25/3$ & $5$\\
$1$ & $X_{1,22/3}$ & $22/3$ & $6$\\
$2$ & $X_{1,19/3}$ & $19/3$ & $7$\\
$3$ & $X_{1,16/3}$ & $16/3$ & $8$\\
$4$ & $X_{1,13/3}$ & $13/3$ & $9$\\
$5$ & $X_{1,10/3}$ & $10/3$ & $10$\\
$6$ & $X_{1,7/3}$ & $7/3$ & $11$\\
$7$ & $X_{1,4/3}$ & $4/3$ & $12$\\
$8$ & $X_{1,1/3}$ & $1/3$ & $13$\\
\bottomrule
\end{tabular}
\caption{The one-point cascade: blow-ups of $\PP(1,1,3)$ at $s$ smooth points. Here
$K_X^2=25/3-s$ and $\dim\HCR^\bullet(\cX)=5+s$. The starting surface $Z_1$ has Fano index five
and is not itself an index-one member. A general member of $X_{1,1/3}$ is a quasismooth
hypersurface $X_{10}\subset\PP(1,2,3,5)$.}
\label{tab:cascade}
\end{table}

\begin{remark}[Dubrovin's conjecture, qualitative form]
The surfaces of \hyperref[cor:intro]{Corollary~\ref*{cor:intro}} are rational, so their canonical stacks have full
exceptional collections. For the one-point cascade these may be chosen to be strong and to
consist of line bundles \cite[Theorem~5.4]{DerCat}. Together with
\hyperref[cor:intro]{Corollary~\ref*{cor:intro}} this gives, for these surfaces, the qualitative correspondence between
semisimplicity and exceptional collections predicted by the orbifold version of the modified
Dubrovin conjecture. For $X\in X_{k,d}$ the length of the collection is $12-d+\tfrac{4k}{3}$
(\hyperref[prop:rank]{Proposition~\ref*{prop:rank}}).
\end{remark}

We also prove a Hodge-theoretic restriction, adapting the argument of Hertling--Manin--Teleman
\cite{HMT} to these canonical stacks.

\begin{theorem}[A Hodge--Tate obstruction]\label{thm:introB}
If the full even orbifold quantum cohomology of $\cX$ is generically semisimple, then
$H^1(X)$ and $H^3(X)$ vanish and $H^2(X)$ equals $H^{1,1}(X)$. Equivalently, the minimal
resolution $\nu\colon\widetilde X\to X$ satisfies $q(\widetilde X)=p_g(\widetilde X)=0$.
\end{theorem}

For rational surfaces the invariants $q$ and $p_g$ vanish, so the $(p,p)$-part is the full Chen--Ruan cohomology
(\hyperref[prop:ht]{Proposition~\ref*{prop:ht}}). In general the theorem accounts for the restriction to the
$(p,p)$-part in the modified conjecture.

Two more specific problems are left open.

\begin{question}
Let $k\in\{2,4,5\}$. Is the big orbifold quantum cohomology of the canonical stack $\mathcal Z_k$
of the rigid starting surface $Z_k$ generically semisimple?
\end{question}

The surfaces $Z_3$ and $Z_6$ are toric \cite[Remark~A.7]{DerCat}, so \hyperref[cor:intro]{Corollary~\ref*{cor:intro}}(iii)
settles their cascades. The surfaces $Z_2$, $Z_4$ and $Z_5$ are not toric. By
\hyperref[cor:intro]{Corollary~\ref*{cor:intro}}(ii), a positive answer would give generic semisimplicity along the whole
$k$-th cascade.

\begin{question}\label{q:stokes}
For the hypersurface $X_{10}\subset\PP(1,2,3,5)$, do the monodromy data of the quantum
connection of $\cX_{10}$ at a semisimple point agree with the Euler pairing of the full strong
exceptional collection of \cite[Theorem~1.7]{DerCat}, in the sense of the refined Dubrovin
conjecture \cite[Conjecture~5.2]{CDG}? In the conventions of \cite{CDG} this asks whether the
\emph{inverse} of the Stokes matrix is the Euler matrix of the collection, up to the action of
the braid group and changes of sign.
\end{question}

That Euler matrix is computed in \cite[Proposition~6.2]{DerCat}. For smooth projective
varieties with convergent semisimple quantum cohomology, Cruz Morales and Milanov \cite{CMM}
reformulate the refined Dubrovin conjecture of Cotti--Dubrovin--Guzzetti \cite{CDG} in terms of
reflection vectors of the second structure connection
\cite[Theorems~1.4.1 and~1.4.2]{CMM}, which provides a possible framework for
\hyperref[q:stokes]{Question~\ref*{q:stokes}}. The present results concern formal generic semisimplicity, and the
study of Stokes data also requires an analytic quantum connection.

Our theorem complements several results on quantum cohomology under blow-ups. For smooth
blow-ups, Iritani \cite{IritaniBlowup} proves a decomposition of quantum $\mathcal D$-modules,
Gyenge and Szab\'o \cite{GS} determine the asymptotics of the quantum spectrum of smooth
surfaces, and Milanov and Xia \cite{MX} construct reflection vectors. For toric
Deligne--Mumford stacks, Iritani \cite{Iritani} proves decompositions of quantum
$\mathcal D$-modules under discrepant transformations. On the orbifold side, He--Hu
\cite{HeHu}, Chen--Du \cite{CD}, Chen--Du--Hu \cite{CDH} and Chen--Du--Wang \cite{CDW} develop
comparison and reconstruction formulas for Gromov--Witten invariants of weighted blow-ups.

The present paper establishes preservation of generic semisimplicity for canonical stacks under
ordinary blow-ups at smooth points, by orbifold degeneration and Bayer's limit argument. The
surfaces of the cascades belong to the mirror-symmetric classification program for orbifold del
Pezzo surfaces \cite{ACCHKOPPT}, and the quantum periods of del Pezzo surfaces with
$\tfrac13(1,1)$ points were computed by Oneto and Petracci \cite{OP}.

The paper is organized as follows. \hyperref[sec:setting]{Section~\ref*{sec:setting}} recalls orbifold quantum cohomology
and defines generic semisimplicity. \hyperref[sec:splitting]{Section~\ref*{sec:splitting}} and \hyperref[sec:inputs]{Section~\ref*{sec:inputs}}
treat the Chen--Ruan cohomology and the Gromov--Witten invariants of the blow-up, and
\hyperref[sec:degeneration]{Section~\ref*{sec:degeneration}} proves \hyperref[thm:introGW]{Theorem~\ref*{thm:introGW}} by degeneration
(\hyperref[prop:degeneration]{Proposition~\ref*{prop:degeneration}}). \hyperref[sec:reduction]{Section~\ref*{sec:reduction}} constructs the limiting algebra
and proves \hyperref[thm:introA]{Theorem~\ref*{thm:introA}} (\hyperref[thm:main]{Theorem~\ref*{thm:main}}). \hyperref[sec:application]{Section~\ref*{sec:application}}
contains the applications, and \hyperref[sec:necessary]{Appendix~\ref*{sec:necessary}} proves \hyperref[thm:introB]{Theorem~\ref*{thm:introB}}
(\hyperref[prop:necessary]{Proposition~\ref*{prop:necessary}}).

\section{Orbifold quantum cohomology}\label{sec:setting}

We recall the objects used in the paper and fix conventions. The references are Chen--Ruan
\cite{CR} for the cohomology and Abramovich--Graber--Vistoli \cite{AGV} for Gromov--Witten
theory.

\subsection{Canonical stacks and Chen--Ruan cohomology}

Throughout, $X$ is a normal projective surface over $\C$ with only quotient singularities,
$\Sing(X)=\{q_1,\dots,q_m\}$, and $\cX\to X$ is its \emph{canonical stack}: the smooth proper
Deligne--Mumford stack with coarse moduli space $X$ which is an isomorphism over
$X\setminus\Sing(X)$. Near $q_i$ it is $[\C^2/G_i]$, where $G_i\subset GL_2(\C)$ is a finite
subgroup without pseudoreflections. Cohomology has $\C$-coefficients, so that $H^\bullet(\cX)$
coincides with $H^\bullet(X)$.

The \emph{inertia stack} $I\cX$ parametrizes pairs $(x,g)$ of a point of $\cX$ and an
automorphism of it. For a canonical stack it is
\[
I\cX=\cX\sqcup\bigsqcup_{i}\bigsqcup_{(g)\neq1\text{ in }G_i}BC_{G_i}(g),
\]
the second union being over the nontrivial conjugacy classes of $G_i$. Indeed
$I\cX\to\cX$ is finite and unramified, so the identity section is open and closed, and near
$q_i$, with $G=G_i$,
\[
I[\C^2/G]=[\{(v,g):gv=v\}/G]=\bigsqcup_{(g)}[(\C^2)^g/C(g)].
\]
For $g\ne1$ the fixed space $(\C^2)^g$ is a proper linear subspace which is not a line, because
$G$ has no pseudoreflections, so it is $\{0\}$. The component $\cX$ is the \emph{untwisted sector}, and the
others are the \emph{twisted sectors}, each of which is a point with stabilizer the centralizer
$C_{G_i}(g)$. If $g$ has eigenvalues $e^{2\pi ia/r}$ and $e^{2\pi ib/r}$ on $\C^2$, with
$0\le a,b<r$, the \emph{age} of the sector $(g)$ is $(a+b)/r$. The Chen--Ruan cohomology is the
cohomology of $I\cX$ with the degree of each sector shifted by twice its age:
\[
\HCR^\bullet(\cX)=H^\bullet(X)\oplus\bigoplus_{i}\bigoplus_{(g)\ne1}\C\,\mathbf 1_{(g)},\qquad
\deg\mathbf 1_{(g)}=2\age(g)\in\mathbb Q .
\]
It carries the pairing $\la\alpha,\beta\ra=\int_{I\cX}\alpha\cup\iota^*\beta$, where
$\iota(x,g)=(x,g^{-1})$. On the untwisted sector this is the Poincar\'e pairing of the rational
homology manifold $X$. The sector $(g)$ is paired with $(g^{-1})$, and
$\la\mathbf 1_{(g)},\mathbf 1_{(g^{-1})}\ra$ equals $1/|C_{G_i}(g)|$. The pairing is nondegenerate. We
denote by $\HCR^{\mathrm{ev}}(\cX)$ the even part with respect to ordinary cohomological parity
on the components of $I\cX$. It is the sum of $H^0(X)$, $H^2(X)$, $H^4(X)$ and all twisted
classes, whose Chen--Ruan degrees may be fractional. The classes in $H^1(X)$ and $H^3(X)$ are
odd.

\subsection{Gromov--Witten invariants and the quantum product}

Curve classes are elements $\beta$ of $H_2(X;\Z)/\mathrm{tors}$, and
$NE(X)\subset H_2(X;\Z)/\mathrm{tors}$ denotes the monoid generated by the classes of curves,
including $0$. For $\beta\in NE(X)$ and $n\ge0$ let $\mathcal K_{0,n}(\cX,\beta)$ be the stack of
$n$-marked genus-zero twisted stable maps to $\cX$ whose coarse map has class $\beta$. It is a
proper Deligne--Mumford stack with a virtual fundamental class of dimension
\[
\vdim\mathcal K_{0,n}(\cX,\beta)=c_1(\cX)\cdot\beta+n-1-\sum_{j=1}^n\age_j ,
\]
on the component where the $j$-th marking lies in a sector of age $\age_j$. Here
$c_1(\cX)\cdot\beta$ denotes $-K_X\cdot\beta$. The evaluation maps take values in the rigidified inertia
stack $\overline I\cX$ of \cite{AGV}. It has the same coarse space as $I\cX$, hence the same
cohomology with $\C$-coefficients, and we do not distinguish the two in the notation. All
Gromov--Witten invariants in this paper are the genus-zero primary invariants
\[
\la\alpha_1,\dots,\alpha_n\ra_\beta=\la\alpha_1,\dots,\alpha_n\ra^{\cX}_{0,n,\beta}
=\int_{[\mathcal K_{0,n}(\cX,\beta)]^{\mathrm{vir}}}\prod_j\mathrm{ev}_j^*\alpha_j,
\qquad\alpha_j\in\HCR^\bullet(\cX),
\]
with the conventions of \cite{AGV}: classes are pulled back from the rigidified inertia stack,
and the invariants are normalized so that $\la\alpha,\beta,1\ra_0$ is the pairing above and the
degree-zero three-point invariants are the structure constants of the Chen--Ruan cup product.
They vanish unless $\sum_j\deg\alpha_j$ equals
$2(c_1(\cX)\cdot\beta+n-1)$, where $\deg$ is the Chen--Ruan degree. They satisfy the string
equation, the divisor equation
$\la\theta,\alpha_1,\dots,\alpha_n\ra_\beta=(\theta\cdot\beta)\la\alpha_1,\dots,\alpha_n\ra_\beta$
for $\theta\in H^2(X)$ and $\beta\ne0$, and the WDVV equations \cite{AGV}.

\emph{Novikov coefficients.} Let $H$ be an ample class on $X$. For each bound $c$ there are
finitely many $\beta\in NE(X)$ with $H\cdot\beta\le c$, so each $\beta$ has finitely many
decompositions in $NE(X)$, and the set $\Lambda_\cX$ of all formal sums
$\sum_{\beta\in NE(X)}a_\beta q^\beta$ with $a_\beta\in\C$ is a ring. A rational ample class
$\omega$ defines the substitution $q^\beta\mapsto Q^{\omega\cdot\beta}$ into series with rational
exponents. This is the origin of the fractional powers of Novikov variables in
\hyperref[sec:application]{Section~\ref*{sec:application}}.

\emph{The potential and the product.} Choose a homogeneous basis $T_0=1,T_1,\dots,T_{N-1}$ of
$\HCR^{\mathrm{ev}}(\cX)$, with coordinates $t=\sum_at^aT_a$. Let $g_{ab}=\la T_a,T_b\ra$, with
inverse matrix $g^{ab}$, and let
\[
F^{\mathrm{ev}}_\cX=\Bigl\{\textstyle\sum_{\beta\in NE(X)}c_\beta(t)\,q^\beta:\ c_\beta\in\C[[t]]\Bigr\}
\]
be the set of all such formal sums, which is a ring for the same reason as $\Lambda_\cX$. The genus-zero potential is
\[
\Phi_\cX(t)=\sum_{\beta\in NE(X)}\sum_{n\ge0}\frac{q^\beta}{n!}\la t,\dots,t\ra_{\beta}\in F^{\mathrm{ev}}_\cX,
\]
where the terms with $\beta=0$ and $n<3$ are omitted, and the \emph{big quantum product} is
\[
T_a\circ_tT_b=\sum_{c,d}\frac{\partial^3\Phi_\cX}{\partial t^a\,\partial t^b\,\partial t^c}\,g^{cd}\,T_d .
\]
It makes $\HCR^{\mathrm{ev}}(\cX)\otimes F^{\mathrm{ev}}_\cX$ a commutative
$F^{\mathrm{ev}}_\cX$-algebra, the \emph{big orbifold quantum cohomology}. It is associative by
the WDVV equations, and $T_0$ is its unit by the string equation. Its specialization at $t=0$ is the
\emph{small} orbifold quantum cohomology, a $\Lambda_\cX$-algebra with structure constants
$\sum_\beta q^\beta\la T_a,T_b,T_c\ra_\beta$, which at $q=0$ is the Chen--Ruan cup product. By the
divisor equation, the structure constants depend on $q^\beta$ and on the coordinate $t^\theta$ of
a class $\theta\in H^2(X)$ only through $q^\beta e^{t^\theta(\theta\cdot\beta)}$. We write $\circ$
for $\circ_t$, and $\circ_\cX$ when the target has to be specified.

\subsection{The \texorpdfstring{$(p,p)$}{(p,p)}-part}

Since $X$ has quotient singularities, it is a rational homology manifold and $H^k(X)$ carries a
pure Hodge structure of weight $k$. A twisted sector is a point, and its class has Hodge type
$(0,0)$ on the sector. In the Chen--Ruan bigrading it is placed in type
$(\age,\age)$. The shift is the same in both indices, so the condition $p=q$ is the same in
either convention.

\begin{definition}\label{def:pp}
The \emph{$(p,p)$-part} of $\HCR^\bullet(\cX)$ is
\[
\HCR^{pp}(\cX):=H^0(X)\oplus H^{1,1}(X)\oplus H^4(X)\oplus\bigoplus_{\text{twisted sectors}}\C,
\]
the subspace of $\HCR^\bullet(\cX)$ spanned by classes of Hodge type $(p,p)$.
\end{definition}

\begin{lemma}\label{lem:pp}\leavevmode
\begin{enumerate}[label=\textup{(\roman*)},stmt]
\item If $\gamma_i\in\HCR^\bullet(\cX)$ has Hodge type $(p_i,q_i)$, then the invariant
$\la\gamma_1,\dots,\gamma_n\ra_\beta$ vanishes unless $\sum_ip_i$ equals $\sum_iq_i$.
\item The Chen--Ruan pairing is nondegenerate on $\HCR^{pp}(\cX)$, and $\HCR^{pp}(\cX)$ is
orthogonal to all classes of type $(p,q)$ with $p\ne q$.
\item For $t\in\HCR^{pp}(\cX)$ the big quantum product $\circ_t$ maps
$\HCR^{pp}(\cX)\times\HCR^{pp}(\cX)$ to $\HCR^{pp}(\cX)$. So $\HCR^{pp}(\cX)\otimes F_\cX$ is a
unital commutative associative algebra over the ring $F_\cX$ obtained from
$F^{\mathrm{ev}}_\cX$ by setting to zero the coordinates outside $\HCR^{pp}(\cX)$.
\end{enumerate}
\end{lemma}

\begin{proof}
(i) The class $\mathrm{ev}_*[\mathcal K_{0,n}(\cX,\beta)]^{\mathrm{vir}}$ is an algebraic cycle
with rational coefficients on the product of rigidified inertia stacks, whose coarse space is a
projective variety with quotient singularities. Its cohomology class has type $(k,k)$, so it
pairs to zero with $\gamma_1\otimes\dots\otimes\gamma_n$ unless that class has a component of
type $(N-k,N-k)$.
(ii) The pairing of types $(p,q)$ and $(p',q')$ on $X$ vanishes unless $p+p'$ and $q+q'$ both equal $2$, and twisted
sectors pair among themselves.
(iii) Let $a,b,t\in\HCR^{pp}(\cX)$ and let $c$ have type $(p,q)$ with $p\ne q$. By (i) every
invariant $\la a,b,c,t,\dots,t\ra_\beta$ vanishes. So $a\circ_tb$ is orthogonal to all such
$c$, and by (ii) it lies in $\HCR^{pp}(\cX)$. Associativity, commutativity and the unit are
inherited from the full product at the even point $t$.
\end{proof}

\begin{proposition}\label{prop:ht}
Let $\nu\colon\widetilde X\to X$ be the minimal resolution. The following are equivalent:
\begin{enumerate}[label=\textup{(\roman*)},stmt]
\item $\HCR^{pp}(\cX)=\HCR^\bullet(\cX)$;
\item $H^\bullet(X)=\bigoplus_pH^{p,p}(X)$;
\item $q(\widetilde X)=p_g(\widetilde X)=0$.
\end{enumerate}
In particular the condition is birational, and it holds for every rational $X$, hence for
every log del Pezzo surface.
\end{proposition}

\begin{proof}
Twisted sectors always lie in $\HCR^{pp}$, which gives the first equivalence. For the second,
each singular point has a link which is a rational homology sphere, and its exceptional set in
$\widetilde X$ is a tree of rational curves. The Mayer--Vietoris argument of
\hyperref[thm:splitting]{Theorem~\ref*{thm:splitting}}(c) then shows that $H^k(X)\to H^k(\widetilde X)$ is an isomorphism for
$k\ne2$ and injective for $k=2$ with cokernel spanned by classes of exceptional curves, which
have type $(1,1)$. It is a morphism of Hodge structures, so $h^{1,0}(X)$ equals $q(\widetilde X)$ and
$h^{2,0}(X)$ equals $p_g(\widetilde X)$, and $H^3$ is dual to $H^1$. Finally $q$ and $p_g$ are birational invariants
of smooth projective surfaces.
\end{proof}

\subsection{Generic semisimplicity}

\begin{definition}\label{def:ss}
By \hyperref[lem:pp]{Lemma~\ref*{lem:pp}}(iii), $\HCR^{pp}(\cX)\otimes F_\cX$ is a finite free commutative
$F_\cX$-algebra. The $(p,p)$-orbifold quantum cohomology of $\cX$ is \emph{generically
semisimple} if the discriminant of its trace form,
\[
\disc(\cX)=\det\bigl(\operatorname{tr}(T_a\circ T_b)\bigr)\in F_\cX,
\]
is nonzero. Here $\operatorname{tr}(x)$ is the trace of the $F_\cX$-linear endomorphism given by
multiplication by $x$, not the Chen--Ruan pairing. When
$\HCR^{pp}(\cX)$ is all of $\HCR^\bullet(\cX)$, we say that the big orbifold quantum cohomology of $\cX$ is
generically semisimple.
\end{definition}

Equivalently, by \hyperref[lem:disc]{Lemma~\ref*{lem:disc}}(ii) below, the algebra is semisimple after extension of
scalars to an algebraic closure of the fraction field of $F_\cX$. This is the condition of
\cite[Def.~2.0.1]{Bayer} that the formal spectral cover be generically unramified. The
discriminant at $t=0$ is that of the small quantum cohomology, so semisimplicity of the small
quantum product, in the sense that its discriminant is nonzero in $\Lambda_\cX$, implies
generic semisimplicity of the big product.

\begin{lemma}\label{lem:disc}\leavevmode
\begin{enumerate}[label=\textup{(\roman*)},stmt]
\item $F_\cX$ is an integral domain, and so are $F_\cX[[Q]]$ and $F_\cX[[Q]][Q^{-1}]$ for a variable $Q$.
\item Let $R$ be a domain of characteristic $0$ and $A$ a finite free commutative $R$-algebra.
Then $\operatorname{Spec}A\to\operatorname{Spec}R$ is \'etale exactly over the open set where the
discriminant of the trace form is invertible. In particular, writing $K$ for the fraction field of $R$ and $\overline K$ for an
algebraic closure of $K$,
\[
\disc(A)\ne0\iff A\otimes_RK\text{ is finite \'etale over }K\iff
A\otimes_R\overline K\cong\overline K^{\,N},\quad N=\operatorname{rk}_RA ,
\]
and this holds if and only if the map is unramified over a dense open subset.
\end{enumerate}
\end{lemma}

\begin{proof}
(i) Choose a linear form on $H_2(X;\mathbb{R})$ that is positive on nonzero effective classes
and injective on $H_2(X;\Z)/\mathrm{tors}$ (a small perturbation of an ample class). It orders
the monomials $q^\beta$, and the lowest term of a product is the product of the lowest terms.
So the Novikov ring is a domain. Power series rings over a domain are domains, and so are their
localizations.
(ii) A finite free algebra is \'etale at a point of the base if and only if its fiber there is a
separable algebra, if and only if the trace form of the fiber is nondegenerate. As
$\operatorname{Spec}R$ is irreducible and reduced, the open set $\{\disc\ne0\}$ is dense if and
only if the discriminant is nonzero in $R$.
\end{proof}

Bayer's coefficient ring has no coordinates along divisor classes. Ours keeps them, and the two
conditions agree, because the substitution $q^\beta\mapsto q^\beta e^{t^\theta(\theta\cdot\beta)}$
of the previous subsection is an injective ring map.

\section{Chen--Ruan cohomology of the blow-up}\label{sec:splitting}

Let $p\in X$ be a smooth point, $\pi\colon\widehat X=\Bl_pX\to X$ the blow-up and
$j\colon D\cong\PP^1\hookrightarrow\widehat X$ the exceptional curve. The surface $\widehat X$
is again normal and projective with quotient singularities, and its canonical stack is
$\tX=\Bl_p\cX=\cX\times_X\widehat X$. The induced map $\tX\to\cX$ is also called $\pi$, and $D$
denotes the exceptional curve on the surface and on its canonical stack. Let
$e\in H_2(\widehat X)$ be the class of $D$, so that $D\cdot e$ equals $-1$. For $\beta\in H_2(X)$ let
$\pi^!\beta\in H_2(\widehat X)$ be the class with $\pi_*\pi^!\beta=\beta$ and
$D\cdot\pi^!\beta=0$. Every curve class $\tilde\beta$ of $\widehat X$ has a unique expression
$\tilde\beta=\pi^!\beta+d\,e$, and then $D\cdot\tilde\beta$ equals $-d$. A class of $\HCR^\bullet(\tX)$ is
\emph{inherited} if it lies in $(I\pi)^*\HCR^\bullet(\cX)$.

\begin{theorem}\label{thm:splitting}\leavevmode
\begin{enumerate}[label=\textup{(\alph*)},stmt,widest=c]
\item \textup{(Inertia.)} The twisted sectors of $\tX$ are those of $\cX$:
\[
I\tX=\tX\sqcup\bigsqcup_{i}\bigsqcup_{(g)\neq1\text{ in }G_i}BC_{G_i}(g).
\]
The map $I\pi$ is $\pi$ on the untwisted sector and an isomorphism on each twisted sector. No
twisted sector of $\tX$ meets $D$.
\item \textup{(Ages.)} Each twisted sector has the same age in $\tX$ as in $\cX$: if $g$ has
eigenvalues $e^{2\pi ia/r},e^{2\pi ib/r}$ with $0\le a,b<r$, the age is $(a+b)/r$.
\item \textup{(Splitting.)} As graded vector spaces
\[
\HCR^\bullet(\tX)=(I\pi)^*\HCR^\bullet(\cX)\oplus\C D,
\]
with $(I\pi)^*$ injective and $D\in H^2(\widehat X)$ the class of the exceptional curve.
\item \textup{(Pairing.)} $(I\pi)^*$ is an isometry, and
\[
\la D,(I\pi)^*\alpha\ra=0\ \text{ for all }\alpha\in\HCR^\bullet(\cX),\qquad\la D,D\ra=-1 .
\]
\item \textup{($(p,p)$-part.)} $\HCR^{pp}(\tX)=(I\pi)^*\HCR^{pp}(\cX)\oplus\C D$.
\end{enumerate}
\end{theorem}

\begin{proof}
\emph{Inertia and ages.} The inertia stack of $\cX$ was described in
\hyperref[sec:setting]{Section~\ref*{sec:setting}}: $I\cX=\cX\sqcup I'\cX$, where $I'\cX$ is the union of the twisted
sectors and lies over $\Sing(X)$. Since the center $p$ is a smooth point, $\pi$ is an
isomorphism in a neighborhood of every stacky point, and $\pi^{-1}(U)=\Bl_pU$ is a smooth
surface, with trivial inertia, for an open $U\ni p$ disjoint from $\Sing(X)$. Inertia restricts
to opens, so $I\tX=\tX\sqcup I'\cX$, with $I\pi$ the identity on $I'\cX$, and no twisted sector
meets $D$. This proves (a). At a stacky point $q_i$ the tangent spaces $T_{q_i}\tX$ and
$T_{q_i}\cX$ are isomorphic as $G_i$-representations, which proves (b).

\emph{Cohomology.} By (a) and (b) the twisted parts agree as graded spaces, so (c) reduces to
$H^\bullet(\widehat X)=\pi^*H^\bullet(X)\oplus\C D$. The map $\pi^*$ is injective because $X$ is
a rational homology manifold and $\pi$ has degree $1$, so that $\pi_*\pi^*$ is the identity. The sum is
direct because $\pi\circ j$ is constant, so $j^*\pi^*\alpha$ vanishes for $\alpha\in H^2(X)$, while
$j^*D=c_1(\mathcal O_{\PP^1}(-1))$ is nonzero. To see that the two summands span, let $B\subset U$ be a
small ball around $p$, $\widehat B=\pi^{-1}(B)\simeq\PP^1$ and $S=B\setminus p\simeq S^3$. Then
$X=(X\setminus p)\cup B$ and $\widehat X=(X\setminus p)\cup\widehat B$, both with intersection
$S$, and $\pi$ maps the Mayer--Vietoris sequence of $X$ to that of $\widehat X$. Let
$\beta\in H^k(\widehat X)$ with $k>0$. The group $H^k(\widehat B)$ is zero unless $k=2$, where it
is spanned by $D|_{\widehat B}$. Subtracting a multiple of $D$, we may assume that
$\beta|_{\widehat B}$ vanishes. Then $\beta|_{X\setminus p}$ restricts to $0$ on $S$, and since
$H^k(B)$ vanishes, Mayer--Vietoris for $X$ gives $\alpha\in H^k(X)$ with
$\alpha|_{X\setminus p}=\beta|_{X\setminus p}$. Now $\beta-\pi^*\alpha$ vanishes on
$X\setminus p$ and on $\widehat B$, hence equals $\tilde\delta(\sigma)$ for some
$\sigma\in H^{k-1}(S)$, and $\tilde\delta(\sigma)=\pi^*\delta(\sigma)$ by naturality. Therefore
$\beta$ equals $\pi^*(\alpha+\delta\sigma)$.

\emph{Pairing.} The pairing matches the sector $(g)$ with $(g^{-1})$, and the untwisted sector
with itself by the Poincar\'e pairing of the coarse space. On twisted classes it is unchanged,
since $I\pi$ is an isomorphism there, and on untwisted inherited classes
$\int_{\widehat X}\pi^*\alpha\cdot\pi^*\beta$ equals $\int_X\alpha\beta$ because $\pi$ has degree
$1$. So $(I\pi)^*$ is an isometry. The class $D$ pairs to zero with twisted classes, which lie in
different sectors. It pairs with $\pi^*\alpha$ only for $\alpha\in H^2(X)$, by degree, and then
$\int_{\widehat X}D\cdot\pi^*\alpha=\int_Dj^*\pi^*\alpha$ vanishes. The self-intersection
$\int_{\widehat X}D^2=\deg\mathcal O_D(D)$ equals $-1$, with no factor $1/|G|$ since $\tX\to\widehat X$ is
an isomorphism near $D$. This proves (d). Finally $\pi^*$ is a morphism of Hodge structures and
$D$ is the class of a curve, so (e) follows from (c).
\end{proof}

\begin{remark}\label{rem:rank}
The dimensions satisfy $\dim\HCR(\tX)=\dim\HCR(\cX)+1$ and
$\dim\HCR(\cX)=\dim H^\bullet(X)+\sum_i(c(G_i)-1)$, where $c(G_i)$ is the number of conjugacy
classes of $G_i$.
\end{remark}

\begin{example}[Blowing up a stacky point]\label{ex:stacky}
Consider the singularity $\tfrac13(1,1)$, that is, $\cX=[\C^2/\mu_3]$ with $\zeta$ acting by
$(\zeta,\zeta)$. There are two ways to blow up the origin, and neither satisfies
\hyperref[thm:splitting]{Theorem~\ref*{thm:splitting}}. In the blow-up of the stack, $[\Bl_0\C^2/\mu_3]$, the group fixes
the exceptional curve pointwise: the two twisted sectors, which were points of ages $\tfrac23$
and $\tfrac43$, become two copies of $\PP^1\times B\mu_3$ of ages $\tfrac13$ and $\tfrac23$, the
rank of Chen--Ruan cohomology increases by $3$, and $\la D,D\ra$ equals $-\tfrac13$. The blow-up of the
coarse space at the singular point is its minimal resolution: the exceptional curve has
self-intersection $-3$, there are no twisted sectors, and the rank drops by $1$.
\end{example}

\section{Gromov--Witten invariants of the blow-up}\label{sec:inputs}

\begin{proposition}[Gromov--Witten invariants of the blow-up]\label{prop:GW}
Let $\alpha_1,\dots,\alpha_n\in\HCR^\bullet(\cX)$, regarded as inherited classes on $\tX$.
\begin{enumerate}[label=\textup{(\roman*)}]
\item \textup{(Degree zero.)} For $n\ge3$ the invariants
$\la\alpha_1,\dots,\alpha_n\ra^{\tX}_0$ and $\la\alpha_1,\dots,\alpha_n\ra^{\cX}_0$ are equal, and,
up to permutation of the insertions, the only nonzero degree-zero invariant with an insertion of
$D$ is $\la D,D,1\ra_0=-1$.
\item \textup{(Comparison.)} For $\beta\ne0$ the invariants
$\la\alpha_1,\dots,\alpha_n\ra^{\tX}_{\pi^!\beta}$ and $\la\alpha_1,\dots,\alpha_n\ra^{\cX}_\beta$
are equal.
\item \textup{(Exceptional classes.)} For $d\ge1$, an invariant of class $d\,e$ with an
inherited insertion vanishes, and the invariant $\la D,\dots,D\ra_{d\,e}$ with $n\ge0$
insertions of $D$ equals $\delta_{d,1}(-1)^n$.
\item \textup{(Vanishing.)} For $\beta\ne0$ and $d>0$ the invariant
$\la\alpha_1,\dots,\alpha_n\ra^{\tX}_{\pi^!\beta+d\,e}$ vanishes.
\end{enumerate}
\end{proposition}

By the divisor equation every insertion of $D$ in a class $\tilde\beta\ne0$ is a factor
$D\cdot\tilde\beta=-d$. Hence \hyperref[prop:GW]{Proposition~\ref*{prop:GW}} determines all invariants of $\tX$ in
terms of those of $\cX$, except
\[
N_{\beta,m}(\alpha):=\la\alpha_1,\dots,\alpha_n\ra^{\tX}_{\pi^!\beta-m\,e},\qquad\beta\ne0,\ m>0,
\]
which do not vanish in general. They remain unrestricted and enter the quantum product of
$\tX$ only through a series which is divisible by the variable $Q$ of
\hyperref[sec:reduction]{Section~\ref*{sec:reduction}}.

Parts (i) and (iii) follow from the local geometry of the exceptional curve and are proved
here. Parts (ii) and (iv) are proved by degeneration in
\hyperref[prop:degeneration]{Proposition~\ref*{prop:degeneration}}, whose proof does not use (i) or (iii). The comparison (ii)
also follows from the weighted-blowup formula of Chen--Du \cite[Theorem~1.8]{CD}, and in the
symplectic category from He--Hu \cite{HeHu}. The vanishing (iv) for smooth targets goes back to
Gathmann \cite{Gathmann}, see \cite[Thm.~3.3.1]{Bayer}, and related vanishing results under
positivity conditions on the center are in \cite{CDF,LY}.

\begin{proof}[Proof of \textup{(i)}]
A constant map with a twisted marking lies over some $q_i$. There $\pi$ is an isomorphism, so
the moduli spaces and obstruction theories of $\tX$ and $\cX$ agree, and $D$ restricts to $0$.
If all markings are untwisted then, in genus $0$, all nodes are untwisted and the moduli space
is $\overline M_{0,n}\times\cX$, without obstruction bundle. For $n>3$ such an invariant
vanishes on both sides by the dimension of $\overline M_{0,n}$, and for $n=3$ it is the
intersection number $\int\alpha\beta\gamma$, with
$\int_{\widehat X}\pi^*(\alpha\beta\gamma)=\int_X\alpha\beta\gamma$. Among the invariants with insertions of $D$, the invariant $\la D,D,1\ra_0=D^2$ equals $-1$,
the invariant $\la D,1,\pi^*\alpha\ra_0$ vanishes by \hyperref[thm:splitting]{Theorem~\ref*{thm:splitting}}(d), and
$\la D,D,\gamma\ra_0$ vanishes for $\deg\gamma>0$ by degree.
\end{proof}

\begin{proof}[Proof of \textup{(iii)}]
A stable map of class $d\,e$ has $\pi_*$-class zero, so it lands in $D$, inside the scheme
locus. Hence all markings are untwisted, and the moduli space and its obstruction theory are
those of the smooth surface $\Bl_pU$. Twisted insertions give $0$, untwisted inherited classes
of positive degree restrict to $0$ on $D$, and an insertion of the class $1$ gives $0$
by the string equation. It remains to treat insertions of $D$ only, including the case of no
insertions. By
the divisor equation $\la D^n\ra_{d\,e}$ equals $(-d)^n\la\ \ra_{d\,e}$. Since $c_1(\tX)\cdot e$
equals $1$, the virtual dimension of $\overline M_{0,0}(\tX,d\,e)$ is $d-1$, so only the case
$d=1$ contributes. For $d=1$ the moduli space
consists of the embedding of $D$, whose deformation and obstruction spaces vanish because
$N_{D/\tX}\cong\mathcal O_{\PP^1}(-1)$. Hence $\la\ \ra_e$ equals $1$.
\end{proof}

\section{Comparison and vanishing by degeneration}\label{sec:degeneration}

This section uses the degeneration formula for orbifold targets of Abramovich--Fantechi
\cite{AF}: deformation invariance \cite[Theorem~4.11]{AF}, the formula itself
\cite[Theorems~0.1 and~5.9]{AF}, and the product rule for disconnected relative invariants
\cite[Proposition~4.14 and Corollary~4.15]{AF}. It also uses the dimension formula of \hyperref[lem:dim]{Lemma~\ref*{lem:dim}}.

\begin{lemma}\label{lem:hyp}
Let $\cW=\Bl_{D\times0}(\tX\times\A^1)$ and $\cW'=\Bl_{p\times0}(\cX\times\A^1)$, with their
projections to $\A^1$.
\begin{enumerate}[label=\textup{(\roman*)}]
\item $\cW$ and $\cW'$ are smooth Deligne--Mumford stacks, flat and proper over the smooth curve
$\A^1$, with projective coarse spaces over $\A^1$, and $0$ is the only critical value.
\item The special fibers are reduced, $\cW_0=\tX\cup_DF$ with $F\cong\mathbb F_1$ and
$\cW'_0=\tX\cup_D\PP^2$: two smooth proper closed substacks meeting transversally along the
smooth divisor $D$.
\item \textup{(Ordinary gluing divisor.)} $D$ and the components $F$, $\PP^2$ lie in the locus
of trivial stabilizers. So the gluing divisor is a scheme, its rigidified inertia is $D$ itself,
and contact orders along it are ordinary positive integers.
\item The twisted sectors of $\cW$ and $\cW'$ are (twisted sector of $\cX$)$\times\A^1$. They
are disjoint from $F$ and from $\PP^2$, and transversal to the special fiber. In particular
twisted insertions can only lie on the component $\tX$ of a special fiber.
\item The insertions used below are restrictions of classes on $I\cW$, respectively $I\cW'$.
\end{enumerate}
\end{lemma}

\begin{proof}
(i) The centers are smooth and lie in the smooth stacks $\tX\times\A^1$, $\cX\times\A^1$, which
are flat and proper over $\A^1$. The blow-up of a smooth stack along a smooth center is smooth,
and flatness over a smooth curve holds because the total space is integral and dominates the
curve. The coarse spaces are $\Bl_{D\times0}(\widehat X\times\A^1)$ and
$\Bl_{p\times0}(X\times\A^1)$, since the centers lie where the stacks agree with their coarse
spaces, and they are projective over $\A^1$. Away from $0$ the maps are smooth.
(ii) The function $t$ vanishes to order one along the center, so the special fiber is the
proper transform of the fiber over $0$ plus the exceptional divisor, both with multiplicity
one. The exceptional divisors are $\PP(N_D\oplus\mathcal O)$ and
$\PP(T_p\cX\oplus\C)\cong\PP^2$. The proper transforms are $\tX$ (the center is a Cartier
divisor in $\tX\times0$) and $\Bl_p\cX=\tX$. They meet along $\PP(N_D)=D$, respectively
$\PP(T_p\cX)=D$, transversally.
(iii) The centers lie in the scheme locus, which is open, and the exceptional divisors lie over
them. (iv) The blow-up maps are representable and are isomorphisms away from the centers, which
do not meet the stacky locus. (v) They are pulled back
along $\rho\colon\cW\to\cX$ and $\rho'\colon\cW'\to\cX$.
\end{proof}

By \hyperref[lem:hyp]{Lemma~\ref*{lem:hyp}} the families $\cW\to\A^1$ and $\cW'\to\A^1$ are degenerations in the
sense of \cite[Convention~2.5 and \S0.4.1]{AF}, so \cite[Theorems~4.11 and~5.9]{AF} apply to
them with the insertions of (v). The condition of \cite[\S4.7.1]{AF} that every connected
component of a disconnected relative map carries a marking is checked in the proof of
\hyperref[prop:degeneration]{Proposition~\ref*{prop:degeneration}}.

\begin{lemma}\label{lem:dim}
Let $(V,C)$ be a smooth projective surface with a smooth curve $C$, $\gamma$ a curve class and
$\mu$ a partition of $C\cdot\gamma$ of length $\ell(\mu)$. The genus-zero relative invariants of
$(V,C)$ with no absolute markings, class $\gamma$ and contact orders $\mu$ are computed on a
virtual class of dimension
\[
-1+c_1(V)\cdot\gamma+\ell(\mu)-C\cdot\gamma ,
\]
and the relative weights are classes in $H^\bullet(C)$.
\end{lemma}

\begin{proof}
This is the standard formula of Jun Li's theory \cite{Li}: the deformation theory is governed by
$T_V(-\log C)$, with $c_1(T_V(-\log C))=c_1(V)-C$, so
\[
\vdim=(\ell(\mu)-3)+\chi\bigl(f^*T_V(-\log C)\bigr)=\ell(\mu)-3+2+(c_1(V)-C)\cdot\gamma .
\]
By the comparison theorem of Abramovich--Marcus--Wise \cite[Theorem~1.1.2 and
Corollary~1.1.3]{AMW}, the virtual class of \cite{AF} for a smooth pair of varieties pushes
forward to Li's, and the relative invariants agree, so the same dimension constraint applies.
When $C$ is a scheme its rigidified inertia is $C$, so the weights of \cite{AF} are classes in
$H^\bullet(C)$.
\end{proof}

\begin{proposition}\label{prop:degeneration}
Let $\beta\ne0$ and let $\alpha_1,\dots,\alpha_n\in\HCR^\bullet(\cX)$ be homogeneous. Then
\begin{enumerate}[label=\textup{(\roman*)}]
\item the invariant $\la\alpha_1,\dots,\alpha_n\ra^{\tX}_{\pi^!\beta+d\,e}$ vanishes for $d>0$,
\item the invariants $\la\alpha_1,\dots,\alpha_n\ra^{\tX}_{\pi^!\beta}$ and
$\la\alpha_1,\dots,\alpha_n\ra^{\cX}_{\beta}$ are equal.
\end{enumerate}
These are parts \textup{(iv)} and \textup{(ii)} of \hyperref[prop:GW]{Proposition~\ref*{prop:GW}}. More
precisely, both invariants in \textup{(ii)} equal a relative invariant of the pair $(\tX,D)$ without
relative markings:
\[
\la\alpha_1,\dots,\alpha_n\ra^{\cX}_{\beta}
=\la\alpha_1,\dots,\alpha_n\mid\emptyset\ra^{(\tX,D)}_{\pi^!\beta}
=\la\alpha_1,\dots,\alpha_n\ra^{\tX}_{\pi^!\beta} .
\]

\end{proposition}

\begin{proof}
A homogeneous class of Chen--Ruan degree $0$ is a multiple of $1$.
If some $\alpha_i$ equals $1$, all invariants in (i) and (ii) vanish by the string equation, as the curve
classes are nonzero. So assume each $\alpha_i$ has positive degree or is twisted.

Consider the degeneration $\cW=\Bl_{D\times0}(\tX\times\A^1)$. Its general fiber $\cW_t$ is
$\tX$, and its central fiber $\cW_0$ is $\tX\cup_DF$ with
\[
F=\PP(N_D\oplus\mathcal O)=\PP(\mathcal O(-1)\oplus\mathcal O)\cong\mathbb F_1 .
\]
The curve $D\subset\tX$ is glued to the section $C_\infty\subset F$ of self-intersection $+1$, and the
other section $C_0$ has self-intersection $-1$. Write $e=[C_0]$ and $f$ for the fiber class. The effective
cone of $F$ is generated by $e$ and $f$, and
\[
C_\infty\cdot(ae+kf)=k,\qquad c_1(F)\cdot(ae+kf)=a+2k .
\]

Let $\rho\colon\cW\to\tX\to\cX$. The insertions are $\rho^*\alpha_i$, classes on the total space.
On the general fiber they restrict to $(I\pi)^*\alpha_i$. The composite
$\cW_t\to\cW\to\tX$ is the identity, so $H_2(\cW_t)\to H_2(\cW)$ is injective and the sum over
curve classes of the general fiber in \cite[Theorem~4.11]{AF} has a single term, the fixed
class $\tilde\beta$. On the special fiber, the degeneration formula
\cite[Theorem~5.9]{AF} nevertheless sums over all splittings, that is, over all pairs of possibly
disconnected graphs with a distribution of the markings, contact orders, and curve classes of
the components in $\tX$ and in $F$ whose total is $\tilde\beta$ in $H_2(\cW)$.

In \cite[\S3.1]{AF} curve classes are algebraic
equivalence classes of curves in the coarse space. An invariant indexed by a homology class is
the finite sum of those indexed by the algebraic classes above it, and the argument below uses
only intersection numbers and push-forwards, which depend on the homology class. Since $\rho|_F$ is the constant map to $p$,
$\rho^*\alpha_i$ restricts to $0$ on $F$. Hence every term of the degeneration formula with an
absolute marking on the $F$ side vanishes.

We now determine which splittings contribute. Consider a connected $F$-side component of a
contributing term: genus $0$, class $ae+kf$ with $a,k\ge0$, no absolute markings, contact
partition $\mu$ with $|\mu|=k$. First, $k$ is at least $1$. Otherwise the component does not meet
$C_\infty$, and as the glued curve is connected it would be the whole curve, of class $a\,e$,
whose image in $\cX$ has class $0$, while $\beta$ is nonzero. So each component carries a relative marking, as required
in \cite[\S4.7.1]{AF}, and by \cite[Corollary~4.15]{AF} a disconnected relative invariant is the
product of the invariants of its connected components. A term of the degeneration formula
therefore vanishes as soon as one of these factors does.

By \hyperref[lem:hyp]{Lemma~\ref*{lem:hyp}}(iii) the
relative weights and contact orders are ordinary: the weights in the gluing formula run over a
basis of $H^\bullet(\PP^1)$ and its dual, and in the notation of \cite[Convention~3.2]{AF} the
indices $f_j$ equal $1$ and $c_j=d_j$. The auxiliary root-stack structure along the divisor used
in \cite{AF} does not affect the invariants \cite[Theorem~4.7]{AF}. By
\hyperref[lem:dim]{Lemma~\ref*{lem:dim}} the component has virtual dimension
\[
\vdim=-1+(a+2k)+\ell(\mu)-k=a+k-1+\ell(\mu),
\]
while its only constraints are the relative weights, classes in $H^0(D)$ or $H^2(D)$ of total
complex degree at most $\ell(\mu)$. A nonzero contribution therefore requires $a+k\le1$, hence
$(a,k)=(0,1)$: each $F$-side component is a single fiber, with one contact of order $1$ and
weight the class of a point of $C_\infty$. There is exactly one fiber through a given point of
$C_\infty$, and this relative invariant is $1$.

To relate the number of fibers to $d$, let $\cE\subset\cW$ be the proper transform of
$D\times\A^1$.
It restricts to $D$ on $\cW_t$ and to $C_0$ on $\cW_0$, and it is disjoint from the
$\tX$-component of $\cW_0$, because that component meets $F$ along $C_\infty$ and
$C_0\cap C_\infty=\emptyset$. For a contributing term with $m$ fibers, the intersection number of $\cE$ with its class is
$m\,(C_0\cdot f)=m$. On the general fiber this number is $D\cdot\tilde\beta=-d$. Hence $d$ equals
$-m\le0$, which proves (i). For $d=0$ there are no fibers, and the only splittings which can
contribute are those
whose second graph is empty (modular graphs are allowed to be empty,
\cite[Definition~4.13]{AF}), with no relative markings. Their contribution is
\[
\la\alpha\ra^{\tX}_{\pi^!\beta}=\la\alpha\mid\emptyset\ra^{(\tX,D)}_{\beta_1},
\]
the relative invariant of the pair $(\tX,D)$ without relative markings, where
$\beta_1\in H_2(\tX)$ has image $\pi^!\beta$ under $\cW_0\to\tX$, so $\beta_1$ is $\pi^!\beta$.

For the comparison with $\cX$ we use the second degeneration
$\cW'=\Bl_{p\times0}(\cX\times\A^1)$, with
$\cW'_0=\tX\cup_D\PP^2$, where $D$ is glued to a line $L$. Again $\cW'_t\to\cW'\to\cX$ is the
identity. Insertions pulled back from $\cX$ restrict to $(I\pi)^*\alpha_i$ on $\tX$ and to $0$ on
$\PP^2$, so no absolute marking lies on the $\PP^2$ side. A $\PP^2$-side component has class
$kL$ with $k\ge1$ and
\[
\vdim=-1+3k+\ell(\mu)-k=2k-1+\ell(\mu)>\ell(\mu),
\]
which the weights cannot match. So the $\PP^2$ side is empty and
\[
\la\alpha\ra^{\cX}_{\beta}=\la\alpha\mid\emptyset\ra^{(\tX,D)}_{\beta_1}
\quad\text{with }\pi_*\beta_1=\beta,\ D\cdot\beta_1=0,
\]
that is, $\beta_1=\pi^!\beta$. The surviving splittings and their contributions are the same as
for the first degeneration, since they involve only the pair $(\tX,D)$, with the same empty
relative condition and the same curve class. Comparing proves (ii).
\end{proof}

\section{Semisimplicity under blow-up}\label{sec:reduction}

In this section $\pi\colon\tX\to\cX$ is the blow-up at a smooth point. We fix a homogeneous basis
$T_0=1,T_1,\dots$ of $\HCR^{pp}(\cX)$, with coordinates $t$, and use the same notation for the
inherited classes on $\tX$. By \hyperref[thm:splitting]{Theorem~\ref*{thm:splitting}}(e) the classes $T_a$ and $D$ form a basis
of $\HCR^{pp}(\tX)$. Let $s$ be the coordinate of $D$ and $T^c$ the basis dual to $T_a$, so that
$T^0=T_\pt$ is the class of a point, and the dual of $D$ is $-D$.

\subsection{The exceptional variable and the coefficient ring}

The ring $F_{\tX}$ consists of the formal sums
$\sum_{\tilde\beta\in NE(\widehat X)}c_{\tilde\beta}(t,s)\,q^{\tilde\beta}$ with
$c_{\tilde\beta}\in\C[[t,s]]$. The exceptional class enters the quantum product of $\tX$ through
the monomial $q^ee^{-s}$, and we set
\[
Q^{-1}:=q^{e}e^{-s},\qquad B:=F_\cX[[Q]] .
\]
The next lemma makes precise in which ring the structure constants of $\tX$ become series in
$Q$, with at most a simple pole.

\begin{lemma}\label{lem:ring}
Let $R\subset F_{\tX}$ be the set of series
\[
f=\sum_{\tilde\beta=\pi^!\beta+de\,\in NE(\widehat X)}c_{\beta,d}(t)\,e^{-ds}q^{\tilde\beta},\qquad c_{\beta,d}\in\C[[t]],
\]
for which there is an integer $d_0$ with $c_{\beta,d}=0$ whenever $d>d_0$.
\begin{enumerate}[label=\textup{(\roman*)}]
\item $R$ is a subring of $F_{\tX}$.
\item The assignment
\[
\varphi(f)=\sum_{d\le d_0}Q^{-d}\Bigl(\sum_{\beta\in NE(X)}c_{\beta,d}(t)\,q^\beta\Bigr)
\]
is well defined, and $\varphi\colon R\to B[Q^{-1}]$ is an injective ring homomorphism, with
$\varphi(e^{-ds}q^{\pi^!\beta+de})=Q^{-d}q^\beta$.
\item The structure constants of the quantum product of $\HCR^{pp}(\tX)$ in the basis
$\{T_a,D\}$ lie in $R$, with $d_0=1$.
\end{enumerate}
\end{lemma}

\begin{proof}
Two facts about $\tilde\beta=\pi^!\beta+de\in NE(\widehat X)$ are used. First, the class
$\beta=\pi_*\tilde\beta$ lies in $NE(X)$. Second, fix an ample class $H$ on $X$ and $\delta>0$ with
$\pi^*H-\delta D$ ample. Then $(\pi^*H-\delta D)\cdot\tilde\beta=H\cdot\beta+\delta d$ is
non-negative, that is, $d\ge-H\cdot\beta/\delta$.

(i) The bounds $d_0$ add under multiplication, and $e^{-d_1s}e^{-d_2s}$ equals $e^{-(d_1+d_2)s}$.

(ii) For each $d$ the inner sum is a formal sum over $NE(X)$, an element of $F_\cX$. The global
bound $d\le d_0$ bounds the order of the pole in $Q$, and a bound depending on $\beta$ would not
suffice. Infinitely many positive powers of $Q$ are allowed in $B=F_\cX[[Q]]$, so
$\varphi(f)$ lies in $Q^{-d_0}B$ and $\varphi$ is well defined. It is injective, because the
coefficients $c_{\beta,d}$ are recovered from $\varphi(f)$ and determine $f$, distinct
$\tilde\beta$ giving distinct monomials $q^{\tilde\beta}$. It is multiplicative, because on both
sides the coefficient of $(\beta,d)$ in a product is the sum over $\beta=\beta_1+\beta_2$ and
$d=d_1+d_2$ of $c_{\beta_1,d_1}c'_{\beta_2,d_2}$, and this sum is finite: there are finitely many
$(\beta_1,\beta_2)$, and for each of them the $d_i$ satisfy $-H\cdot\beta_i/\delta\le d_i\le d_{0,i}$.

(iii) The structure constants are third derivatives of the potential of $\tX$, contracted with
the constant inverse Gram matrix. By the divisor equation a class $\tilde\beta\ne0$ contributes
to the potential $q^{\tilde\beta}e^{-ds}$ times a series in $t$, and $\partial_s$ multiplies
this term by $-d$. By \hyperref[prop:GW]{Proposition~\ref*{prop:GW}}(iii) and (iv) only classes with $d\le1$ occur. The
degree-zero part of the potential is, by \hyperref[prop:GW]{Proposition~\ref*{prop:GW}}(i), the degree-zero part of
$\Phi_\cX$, a series in $t$ alone, plus $-\tfrac12t^0s^2$, whose third derivatives are constants.
\end{proof}

Associativity, the trace form and its discriminant are given by polynomial identities in the
structure constants, so by \hyperref[lem:ring]{Lemma~\ref*{lem:ring}} they may be computed after applying
$\varphi$. We write $\widetilde A_\varphi$ for the free $B[Q^{-1}]$-module with basis
$\{T_a,D\}$ and the product whose structure constants are the images under $\varphi$ of those
of $\tX$. The rings $F_\cX$, $B$ and $B[Q^{-1}]$ are domains by \hyperref[lem:disc]{Lemma~\ref*{lem:disc}}(i).

\subsection{The limiting algebra}

\begin{proposition}[Exceptional degeneration of the quantum product]\label{prop:limit}
Put $\varepsilon:=QD\in\widetilde A_\varphi$ and let $M\subset\widetilde A_\varphi$ be the
$B$-submodule spanned by the $T_a$ and $\varepsilon$.
\begin{enumerate}[label=\textup{(\roman*)}]
\item $M$ is a $B$-subalgebra of $\widetilde A_\varphi$, free of rank
$\dim\HCR^{pp}(\cX)+1$, and $M[Q^{-1}]=\widetilde A_\varphi$.
\item The image of $\varepsilon$ in $M/QM$ is an idempotent, and there is an isomorphism of
$F_\cX$-algebras
\[
M/QM\;\cong\;F_\cX\,\varepsilon\times\bigl(\HCR^{pp}(\cX)\otimes F_\cX,\circ_\cX\bigr).
\]
\item In the basis $\{T_a,\varepsilon\}$, the discriminant of $M/QM$ equals the discriminant of
the $(p,p)$-orbifold quantum cohomology of $\cX$ in the basis $\{T_a\}$.
\end{enumerate}
\end{proposition}

\begin{proof}
By the divisor equation the class $\pi^!\beta-m\,e$ contributes
$q^{\pi^!\beta-me}e^{ms}N_{\beta,m}(t)$ to the potential of $\tX$, with image
$q^\beta Q^mN_{\beta,m}(t)$ under $\varphi$. On $R$ the identities
$\varphi\circ\partial_s=Q\partial_Q\circ\varphi$ and
$\varphi\circ\partial_a=\partial_a\circ\varphi$ hold, because
$\partial_s(c\,e^{-ds}q^{\tilde\beta})=-d\,c\,e^{-ds}q^{\tilde\beta}$ and
$Q\partial_QQ^{-d}=-d\,Q^{-d}$. So the third derivatives of the part of the potential which lies
in $R$ may be computed after applying $\varphi$. The remaining term $-\tfrac12t^0s^2$ is
differentiated directly and contributes only the constant $-1$ to
$\partial_s\partial_s\partial_0$. With this convention, by \hyperref[prop:GW]{Proposition~\ref*{prop:GW}}, after applying $\varphi$ the potential of $\tX$ is
\[
\widetilde\Phi=\Phi_\cX(t)-\tfrac12t^0s^2+Q^{-1}+\Phi_\mix,\qquad
\Phi_\mix=\sum_{\beta\ne0,\ m>0}q^\beta Q^mN_{\beta,m}(t)\in Q\cdot B .
\]
Indeed, the classes $\pi^!\beta$ with $\beta\ne0$ and the inherited degree-zero terms give
$\Phi_\cX$ by (i) and (ii), the term $-\tfrac12t^0s^2$ comes from $\la D,D,1\ra_0=-1$, the class
$e$ gives $q^ee^{-s}=Q^{-1}$ by (iii), and no other class with $d>0$ contributes, by (iii) and
(iv).

By \hyperref[lem:pp]{Lemma~\ref*{lem:pp}}(iii), applied to $\tX$, products of the classes $T_a$
and $D$ have no component outside $\HCR^{pp}(\tX)$. Taking third derivatives of $\widetilde\Phi$
gives
\begin{align*}
D\circ D&=Q^{-1}D-T_\pt+\sum_c(Q\partial_Q)^2\partial_c\Phi_\mix\,T^c-(Q\partial_Q)^3\Phi_\mix\,D,\\
D\circ T_a&=\delta_{a0}D+\sum_cQ\partial_Q\partial_a\partial_c\Phi_\mix\,T^c-(Q\partial_Q)^2\partial_a\Phi_\mix\,D,\\
T_a\circ T_b&=T_a\circ_\cX T_b+\sum_c\partial_a\partial_b\partial_c\Phi_\mix\,T^c-Q\partial_Q\partial_a\partial_b\Phi_\mix\,D.
\end{align*}

\emph{Proof of} (i). Substituting $D=Q^{-1}\varepsilon$ and using $\Phi_\mix\in Q\cdot B$,
\begin{align*}
\varepsilon\circ\varepsilon&=\varepsilon-Q^2T_\pt+Q^2\sum_c(Q\partial_Q)^2\partial_c\Phi_\mix\,T^c-Q(Q\partial_Q)^3\Phi_\mix\,\varepsilon,\\
\varepsilon\circ T_a&=\delta_{a0}\varepsilon+Q\sum_cQ\partial_Q\partial_a\partial_c\Phi_\mix\,T^c-(Q\partial_Q)^2\partial_a\Phi_\mix\,\varepsilon,\\
T_a\circ T_b&=T_a\circ_\cX T_b+\sum_c\partial_a\partial_b\partial_c\Phi_\mix\,T^c-Q^{-1}\bigl(Q\partial_Q\partial_a\partial_b\Phi_\mix\bigr)\varepsilon ,
\end{align*}
and all coefficients on the right lie in $B$. So $M$ is closed under the product. The module $M$ is free on
$\{T_a,\varepsilon\}$, contains the unit $T_0$, and generates $\widetilde A_\varphi$ after
inverting $Q$.

\emph{Proof of} (ii). Reducing the three formulas modulo $Q$ gives, in $A:=M/QM$,
\[
\varepsilon\circ\varepsilon=\varepsilon,\qquad\varepsilon\circ T_a=\delta_{a0}\varepsilon,\qquad
T_a\circ T_b=T_a\circ_\cX T_b-c_{ab}\,\varepsilon,\quad
c_{ab}=\sum_{\beta\ne0}q^\beta\,\partial_a\partial_bN_{\beta,1}\in F_\cX .
\]
Thus $\varepsilon$ is an idempotent of the $F_\cX$-algebra $A$, and $A$ decomposes as
$\varepsilon A\times(1-\varepsilon)A$. By the second relation $\varepsilon A$ is
$F_\cX\,\varepsilon$, free of rank one. The projection
$A\to A/\varepsilon A$ identifies $(1-\varepsilon)A$ with $A/\varepsilon A$, which is free on the
classes of the $T_a$ with product $T_a\circ_\cX T_b$ by the third relation.

\emph{Proof of} (iii). The basis $\{\varepsilon,(1-\varepsilon)T_a\}$ of $A$ is adapted to the
product decomposition, and in it the discriminant is the product of the discriminants of the
factors, namely $1$ for $F_\cX\,\varepsilon$ and the discriminant of $\cX$ for the other
factor. Since $(1-\varepsilon)T_a$ equals $T_a-\delta_{a0}\varepsilon$, the change of basis from
$\{T_a,\varepsilon\}$ has determinant $1$.
\end{proof}

\begin{remark}
The inherited classes need not form a subalgebra of $M/QM$, since their products may have
exceptional components $c_{ab}\,\varepsilon$. The decomposition of
\hyperref[prop:limit]{Proposition~\ref*{prop:limit}} arises instead from the idempotent $\varepsilon$. This is the
rank-one instance of Bayer's limiting-algebra construction \cite[\S3.4]{Bayer}.
\end{remark}

\subsection{The main theorem}

\begin{theorem}\label{thm:main}
Let $X$ be a normal projective surface with quotient singularities and $\cX$ its canonical
stack. If the $(p,p)$-orbifold quantum cohomology of $\cX$ is generically semisimple, then so
is that of the canonical stack of the blow-up of $X$ at any finite set of smooth points. If
$q$ and $p_g$ vanish for a resolution of $X$, for instance if $X$ is rational, this is the full orbifold
quantum cohomology.
\end{theorem}

\begin{proof}
Consider first the blow-up at one point. By \hyperref[prop:limit]{Proposition~\ref*{prop:limit}}(i) the discriminant
$\disc_B(M)$ of the free $B$-algebra $M$ in the basis $\{T_a,\varepsilon\}$ is an element of
$B$, and by (iii) its reduction modulo $Q$ is the discriminant of $\cX$, which is nonzero by
hypothesis. So $\disc_B(M)$ is nonzero. In the basis $\{T_a,D\}$ of $\widetilde A_\varphi$ the
discriminant is $Q^{-2}\disc_B(M)$, which is nonzero in the domain $B[Q^{-1}]$. By
\hyperref[lem:ring]{Lemma~\ref*{lem:ring}} it is the image under the injective homomorphism $\varphi$ of the
discriminant of the $(p,p)$-orbifold quantum cohomology of $\tX$, which is therefore nonzero.

The surface $\widehat X$ satisfies the same hypotheses as $X$, so the argument can be iterated. The last assertion is \hyperref[prop:ht]{Proposition~\ref*{prop:ht}}.
\end{proof}

\section{Applications to toric surfaces and log del Pezzo cascades}\label{sec:application}

\subsection{Weighted projective planes and cascades}

\begin{proposition}\label{prop:wps}
Let $w=(w_0,\dots,w_n)$ be positive integers. The small orbifold quantum cohomology of the
weighted projective stack $\mathcal P(w)$ is semisimple after inverting the Novikov variable.
Consequently the big orbifold quantum cohomology of $\mathcal P(w)$ is generically semisimple in
the sense of \hyperref[def:ss]{Definition~\ref*{def:ss}}.
\end{proposition}

\begin{proof}
By Coates--Corti--Lee--Tseng \cite[Corollary~1.2]{CCLT}, the small quantum orbifold cohomology
of $\mathcal P(w)$ is a free module of rank $N=w_0+\dots+w_n$ over
$\Lambda=\C[[Q^{1/\operatorname{lcm}(w_i)}]]$, it satisfies
\[
P^N=\frac{Q\,e^t}{w_0^{w_0}\cdots w_n^{w_n}}
\]
for the hyperplane class $P$, and after inverting $Q$ it is generated by $P$. So after inverting
$Q$ it is $\Lambda[Q^{-1}][P]/(P^N-c\,Q)$ with $c\ne0$, a surjection between free modules of the
same rank being an isomorphism. The polynomial $x^N-c\,Q$ and its derivative have no common
root for $Q\ne0$, so this algebra is \'etale over $\Lambda[Q^{-1}]$ and the discriminant of the
free $\Lambda$-algebra is a nonzero element of $\Lambda$. The group $H_2$ of the coarse space
has rank one, so the substitution $q^\beta\mapsto Q^{\deg\beta}$ of
\hyperref[sec:setting]{Section~\ref*{sec:setting}}, with $\deg\beta=c_1(\mathcal O(1))\cdot\beta$, is injective, and the
small quantum cohomology is the specialization of $\HCR\otimes F_{\mathcal P(w)}$ at $t=0$. So the
discriminant in $F_{\mathcal P(w)}$ is nonzero.
\end{proof}

\begin{example}
For weights $(1,1,3)$ the group $H_2(\PP(1,1,3);\Z)$ is generated by the class $\ell$ of a
ruling of the cone, with $c_1(\mathcal O(1))\cdot\ell=\tfrac13$, so $q^\ell$ becomes $Q^{1/3}$. The rank is
$5$, with basis $1,P,P^2,\mathbf 1_{1/3},\mathbf 1_{2/3}$, and
the relations of \cite{CCLT} specialize at $t=0$ to
\[
P^3=\tfrac13Q^{1/3}\mathbf 1_{1/3},\qquad P\,\mathbf 1_{1/3}=\tfrac13Q^{1/3}\mathbf 1_{2/3},\qquad
P\,\mathbf 1_{2/3}=\tfrac13Q^{1/3},\qquad 27P^5=Q .
\]
\end{example}

\begin{corollary}[Blow-ups of weighted projective planes]\label{cor:cascade}
Let $a,b,c$ be pairwise coprime positive integers, let $X_s$ be obtained from $\PP(a,b,c)$ by
$s\ge0$ successive blow-ups at smooth points, and let $\cX_s$ be its canonical stack. Then the
big orbifold quantum cohomology of $\cX_s$ is generically semisimple.
\end{corollary}

\begin{proof}
Since the weights are pairwise coprime, the stack $\mathcal P(a,b,c)$ has trivial stabilizers in
codimension one, so it is the canonical stack of $\PP(a,b,c)$. Apply
\hyperref[prop:wps]{Proposition~\ref*{prop:wps}} and then \hyperref[thm:main]{Theorem~\ref*{thm:main}} $s$ times. The surface $X_s$ is rational, so by
\hyperref[prop:ht]{Proposition~\ref*{prop:ht}} the $(p,p)$-part is everything.
\end{proof}

\begin{remark}
The plane $\PP(1,1,k)$ has a single singular point, of type $\tfrac1k(1,1)$. By Cavey and Prince
\cite{CP}, for $k>3$, $k+5$ of the $k+6$ deformation families of del Pezzo surfaces with a single
$\tfrac1k(1,1)$ point consist of blow-ups of $\PP(1,1,k)$ at smooth points.
\hyperref[cor:cascade]{Corollary~\ref*{cor:cascade}} gives generic semisimplicity for all members of these families.
\end{remark}

We return to the families $X_{k,d}$ of Corti and Heuberger \cite{CH} and their starting surfaces
$Z_k$, with the notation of the introduction.

\begin{proposition}\label{prop:rank}
Let $X\in X_{k,d}$. Then
\[
\dim\HCR^\bullet(\cX)=\dim\HCR^{pp}(\cX)=12-d+\frac{4k}{3} ,
\]
which is the length of the full exceptional collections of \cite[Theorem~1.2]{DerCat}.
\end{proposition}

\begin{proof}
Let $\nu\colon\widetilde X\to X$ be the minimal resolution. Each point of type
$\tfrac13(1,1)$ is resolved by a single $(-3)$-curve of discrepancy $-\tfrac13$, so
$K_{\widetilde X}^2$ equals $d-\tfrac k3$. As $\widetilde X$ is a smooth rational surface,
the dimension of $H^\bullet(\widetilde X)$ is $12-K_{\widetilde X}^2=12-d+\tfrac k3$. By the proof of
\hyperref[prop:ht]{Proposition~\ref*{prop:ht}}, the dimension of $H^\bullet(X)$ is $\dim H^\bullet(\widetilde X)-k$, and
each singular point contributes two twisted sectors. Hence
$\dim\HCR^\bullet(\cX)$ equals $12-d+\tfrac k3-k+2k$. The first equality is
\hyperref[prop:ht]{Proposition~\ref*{prop:ht}}.
\end{proof}

\begin{corollary}[Semisimplicity along the cascades]
Let $X\in X_{k,d}$.
\begin{enumerate}[label=\textup{(\roman*)}]
\item If the big orbifold quantum cohomology of $\mathcal Z_k$ is generically semisimple, then so
is that of $\cX$.
\item For $k=1$ the big orbifold quantum cohomology of $\cX$ is generically semisimple.
\end{enumerate}
\end{corollary}

\begin{proof}
(i) The surface $X$ is obtained from $Z_k$ by blow-ups at smooth points, so the assertion
follows from \hyperref[thm:main]{Theorem~\ref*{thm:main}} and \hyperref[prop:ht]{Proposition~\ref*{prop:ht}}. (ii) This is \hyperref[cor:cascade]{Corollary~\ref*{cor:cascade}}.
\end{proof}

\begin{remark}\label{rem:fec}
Let $X$ be a rational projective surface with quotient singularities and
$\nu\colon\widetilde X\to X$ its minimal resolution. The full exceptional collection on $\cX$
obtained from one on $\widetilde X$ and the decomposition of \cite[Theorems~1.3 and~1.4]{IU}
has one object for each non-special irreducible representation of the local groups $G_i$, in
addition to those of $\widetilde X$. The special nontrivial representations correspond to the
exceptional curves of $\nu$, so its length is
\[
\dim H^\bullet(\widetilde X)-\#\{\text{exceptional curves}\}+\sum_i\bigl(c(G_i)-1\bigr)
=\dim\HCR^\bullet(\cX),
\]
by \hyperref[rem:rank]{Remark~\ref*{rem:rank}} and the proof of \hyperref[prop:ht]{Proposition~\ref*{prop:ht}}. For $X\in X_{k,d}$ this
is the number of \hyperref[prop:rank]{Proposition~\ref*{prop:rank}}.
\end{remark}

\subsection{General toric starting surfaces}

Gonz\'alez and Woodward \cite[Corollary~4.20]{GW} prove that the quantum cohomology of a proper
toric orbifold with projective coarse moduli space, presented as the quotient of a vector space
by a torus, is semisimple over the universal Novikov field, at the bulk deformation given by
the term without markings of the quantum Kirwan map, for generic symplectic classes. To
deduce generic semisimplicity in the formal sense of \hyperref[def:ss]{Definition~\ref*{def:ss}} we need three
things: a specialization criterion, a presentation of the canonical stack of the required kind,
and the positivity of the bulk point at which their theorem holds.

\begin{lemma}\label{lem:special}
Let $\Lambda\supset\C$ be a field which is complete for a non-archimedean valuation $v$, trivial
on $\C$, and contains elements $q^\rho$, $\rho\in\mathbb Q_{\ge0}$, with
$q^\rho q^{\rho'}=q^{\rho+\rho'}$ and $v(q^\rho)=\rho$, for instance the universal Novikov
field. Let $\omega$ be a rational ample class on $X$ and let
$\tau\in\HCR^{pp}(\cX)\otimes\Lambda$ have all coordinates $\tau_a$ of positive valuation.
\begin{enumerate}[label=\textup{(\roman*)}]
\item The assignment
$\sum_\beta c_\beta(t)\,q^\beta\mapsto\sum_\beta c_\beta(\tau)\,q^{\omega\cdot\beta}$ is a
well-defined ring homomorphism $\mathrm{ev}_{\omega,\tau}\colon F_\cX\to\Lambda$.
\item If the $\Lambda$-algebra $\HCR^{pp}(\cX)\otimes\Lambda$ with structure constants
$\mathrm{ev}_{\omega,\tau}(c_{ab}^c)$, that is, the quantum product at the bulk point $\tau$
with Novikov weights $q^{\omega\cdot\beta}$, is semisimple over an algebraic closure of
$\Lambda$, then the $(p,p)$-orbifold quantum cohomology of $\cX$ is generically semisimple.
\end{enumerate}
\end{lemma}

\begin{proof}
(i) A power series $c_\beta(t)$ in finitely many variables converges at $\tau$ because
the $\tau_a$ have positive valuation and $\Lambda$ is complete, and $v(c_\beta(\tau))$ is
non-negative. Since $\omega$ is ample,
for each bound there are finitely many effective $\beta$ with $\omega\cdot\beta$ below it, so
$v(c_\beta(\tau)q^{\omega\cdot\beta})$ tends to infinity and the sum over $\beta$ converges. In a
complete non-archimedean field convergent series may be rearranged and multiplied termwise, so
the map is additive and multiplicative. (ii) The discriminant of the specialized algebra is
$\mathrm{ev}_{\omega,\tau}$ of the discriminant in $F_\cX$, and it is nonzero by
\hyperref[lem:disc]{Lemma~\ref*{lem:disc}}.
\end{proof}

It is stated in \cite[Introduction]{GW} that every smooth proper toric Deligne--Mumford stack
with projective coarse moduli space is such a quotient. For canonical stacks of surfaces we make
the presentation explicit, because the Cox group may be disconnected and auxiliary coordinates,
the spurious inequalities of \cite[Notation~1.9(c)]{GW}, are then needed.

\begin{lemma}\label{lem:torus}
Let $Y$ be a projective toric surface with quotient singularities, with fan $\Sigma$ in
$N=\Z^2$ and primitive ray generators $v_1,\dots,v_m$, and let $\mathcal Y$ be its canonical
stack. Choose $v_{m+1},\dots,v_{m+r}\in N$, with $r\ge0$, such that $v_1,\dots,v_{m+r}$ generate
$N$, and let $\widetilde G\subset(\C^*)^{m+r}$ be the kernel of the homomorphism
$(\C^*)^{m+r}\to N\otimes\C^*$ defined by the $v_j$.
\begin{enumerate}[label=\textup{(\roman*)}]
\item The group $\widetilde G$ is a torus of dimension $m+r-2$, and its weights on $\C^{m+r}$
span the character space and lie in an open half-space.
\item There is an isomorphism $\mathcal Y\cong[(U\times(\C^*)^r)/\widetilde G]$, where
$U\subset\C^m$ is the Cox open set of $\Sigma$.
\item The open set $U\times(\C^*)^r$ is the semistable locus of $\C^{m+r}$ for a rational character of
$\widetilde G$, all semistable points are stable, and this remains true for nearby characters.
\end{enumerate}
\end{lemma}

\begin{proof}
(i) Let $L$ be the kernel of the map $\Z^{m+r}\to N$ defined by the $v_j$. This map is
surjective and $N$ is free, so the sequence $0\to L\to\Z^{m+r}\to N\to0$ stays exact after
tensoring with $\C^*$, and $\widetilde G=L\otimes\C^*$ is a torus of dimension $m+r-2$. Its weights are the columns of a Gale dual matrix, of full rank.
They lie in an open half-space if and only if there is a relation $\sum_jc_jv_j=0$ with all
$c_j>0$. Since $\Sigma$ is complete, $v_1,\dots,v_m$ satisfy such a relation and each
$-v_{m+i}$ is a nonnegative combination of them. Adding these relations gives one with all
coefficients positive.

(ii) The Cox group $G\subset(\C^*)^m$ is the kernel of
$(\C^*)^m\to N\otimes\C^*$, and $[U/G]$ is the canonical stack $\mathcal Y$
of the simplicial toric variety $Y$. The projection $\widetilde G\to(\C^*)^r$ to the last $r$
coordinates has kernel $G$, and it is surjective because $(\C^*)^m\to N\otimes\C^*$ is
surjective. Using it to normalize the last $r$ coordinates to $1$ gives
$[(U\times(\C^*)^r)/\widetilde G]\cong[U/G]$.

(iii) Let $\lambda_1,\dots,\lambda_m$ define the
moment polytope $P=\{u:\la u,v_j\ra+\lambda_j\ge0,\ j\le m\}$ of an ample class on $Y$, so that
$\Sigma$ is the normal fan of $P$, and choose $\lambda_{m+i}$ so large that
$\la u,v_{m+i}\ra+\lambda_{m+i}>0$ on $P$. Consider the character of $\widetilde G$ defined by
$(\lambda_j)_{j\le m+r}$. A point $x\in\C^{m+r}$ is semistable for it if and only if the
hyperplanes $\{\la u,v_j\ra+\lambda_j=0\}$, for the indices $j$ with $x_j=0$, have a common
point in the polyhedron cut out by all $m+r$ inequalities. By the choice of the
$\lambda_{m+i}$ this polyhedron is $P$ and the additional hyperplanes do not meet it. Hence a
semistable point has nonzero last $r$ coordinates, and its vanishing coordinates among the first
$m$ correspond to facets of $P$ with a common point, that is, to rays spanning a cone of
$\Sigma$. So the semistable locus is $U\times(\C^*)^r$. The stabilizer of a point with nonzero
last $r$ coordinates lies in the kernel $G$ of $\widetilde G\to(\C^*)^r$, and for $x\in U$ whose
vanishing coordinates correspond to a cone $\sigma$ of $\Sigma$ it is
$\{t\in(\C^*)^\sigma:\prod_{j\in\sigma}t_j^{v_j}=1\}$, which is finite because the generators of
the simplicial cone $\sigma$ are linearly independent. Semistable points with finite stabilizers
are stable. All these conditions persist under small changes of
$(\lambda_j)$: the polytope stays simple with the same normal fan, and the additional
inequalities stay strict.
\end{proof}

\begin{example}[The surfaces $Z_3$ and $Z_6$]\label{ex:Z36}
By \cite[Remark~A.7 and Appendix~B]{DerCat} the surfaces $Z_3$ and $Z_6$ are toric, with ray
generators
\begin{align*}
Z_3&:\ (1,0),\ (-1,3),\ (-2,3),\ (-1,0),\ (0,-1),\\
Z_6&:\ (1,0),\ (-1,3),\ (-2,3),\ (-1,0),\ (1,-3),\ (2,-3).
\end{align*}
For $Z_3$ the rays generate $N$, so no auxiliary vector is needed and $\mathcal Z_3$ is
$[U/(\C^*)^3]$. For $Z_6$ the rays generate the sublattice $\Z\times3\Z$ of index $3$: the class
group has $3$-torsion, in agreement with $\operatorname{Br}(Z_6)\cong\Z/3$
\cite[Theorem~1.4]{DerCat}, the Cox group is $(\C^*)^4\times\mu_3$, and $\mathcal Z_6$ is
$[S_6/\mu_3]$ for the smooth toric del Pezzo surface $S_6$ of degree $6$. Adding the vector
$v_7=(0,1)$ gives $r=1$ and $\widetilde G=(\C^*)^5$. The character of the seventh coordinate is
divisible by $3$, so its kernel is $(\C^*)^4\times\mu_3$, as it must be.
\end{example}

For the positivity, let a torus $G$ act on a vector space $V=\C^n$ with weights
$\mu_1,\dots,\mu_n$ which span $\mathfrak g^\vee$ and lie in an open half-space, and let
$\omega\in\mathfrak g^\vee_{\mathbb Q}$ be a class for which every semistable point is stable, as
in \cite[Notation~1.5]{GW}. We use the affine gauged maps of \cite{GW,Woodward} and the
compactified moduli spaces $\overline{\mathcal M}{}^G_{n,1}(\A,V,d)$ of stable $n$-marked affine
gauged maps of class $d\in H_2^G(V,\mathbb Q)$. The additional marking is the point at infinity,
and the number $\la d,\omega\ra$ is the \emph{energy} of the class $d$.

\begin{lemma}[Positivity of the bulk point]\label{lem:pos}
The moduli space $\overline{\mathcal M}{}^G_{0,1}(\A,V,d)$ of stable affine gauged maps without
interior markings is empty unless $\la d,\omega\ra>0$. Consequently the term without markings of
the quantum Kirwan map \cite[Theorem~1.4]{GW}, denoted $\kappa_V^G(0)$ in
\cite[Example~2.13(a)]{GW},
\[
\tau_\omega:=\kappa_V^{G,0}=\sum_dq^{\la d,\omega\ra}\,\mathrm{ev}_{d,\infty,*}\bigl[\overline{\mathcal M}{}^G_{0,1}(\A,V,d)\bigr]^{\mathrm{vir}},
\]
has all coordinates of positive valuation in the universal Novikov field.
\end{lemma}

\begin{proof}
By \cite[Theorem~2.4]{GW} an affine gauged map of class
$d$ is given by polynomials $u_1,\dots,u_n$ with $\deg u_j\le\la\mu_j,d\ra$, such that the vector
$u(\infty)$ of coefficients of $z^{\la\mu_j,d\ra}$ is semistable. We first show that its energy
is non-negative and vanishes only for $d=0$. Let $I$ be the set of $j$ with
$u(\infty)_j\ne0$. Then $\la\mu_j,d\ra$ is a non-negative integer for $j\in I$, and by the
description of the semistable locus in \cite[Notation~1.5(b)]{GW} the class $\omega$ lies in the
cone $C_I$ spanned by the $\mu_j$, $j\in I$. Since $u(\infty)$ is stable, its stabilizer is
finite, so the $\mu_j$, $j\in I$, span $\mathfrak g^\vee$. If $\omega$ were on the boundary of
$C_I$, it would lie in $C_J$ for some $J\subset I$ whose weights do not span. A point with
support $J$ would then be semistable with positive-dimensional stabilizer, which is excluded.
Hence $\omega$ is interior to $C_I$, and it can be written as $\omega=\sum_{j\in I}a_j\mu_j$ with
all $a_j>0$. Therefore
\[
\la d,\omega\ra=\sum_{j\in I}a_j\la\mu_j,d\ra\ \ge0,
\]
and equality forces $\la\mu_j,d\ra=0$ for all $j\in I$, hence $d=0$ because these weights span.
For $d=0$ every $u_j$ has degree at most $0$, so the map is constant.

It remains to exclude stable configurations of zero energy without interior markings. A point
of $\overline{\mathcal M}{}^G_{0,1}(\A,V,d)$ has as
domain a tree of rational curves, each with a scaling which is finite, zero or infinite, and its
only marking is the point at infinity, on the root component \cite[Section~2]{Woodward}. A
component with finite scaling carries an affine gauged map to $V/G$, a component with infinite
scaling carries a map to the quotient $V\qu G$, and a component with zero scaling carries a map
to $V$, which is constant because $V$ is affine \cite[proof of Proposition~2.9]{GW}. The special
points of a component are its nodes and the marking. The stability condition is that a component
on which the map is constant has a stable domain: at least two special points if its scaling is
finite, and at least three if its scaling is zero or infinite
\cite[Definition~2.19]{Woodward}.

The energy $\la d,\omega\ra$ is the sum of the energies of the
components. These are non-negative and vanish only on components where the map is constant: for
finite scaling by the first part of the proof, for zero scaling trivially, and for infinite scaling because
the class induced by $\omega$ is ample on the coarse moduli space of $V\qu G$. Indeed, the
weights lie in an open half-space, so the only invariant polynomials are constants, this coarse
space is $\operatorname{Proj}\bigoplus_{k\ge0}\C[V]^{G,k\omega}$, and a multiple of $\omega$
descends to $\mathcal O(1)$.

Suppose that $\la d,\omega\ra$ vanishes. Then the map is constant on
every component. If the tree has one vertex, that component has the marking at infinity as its
only special point. If it has several vertices, it has at least two leaves, at most one of which
carries the marking at infinity, and any other leaf has its node as its only special point. In
both cases the stability condition fails, which proves the first assertion.

Consequently only classes with $\la d,\omega\ra>0$ contribute to $\tau_\omega$. By
\cite[Proposition~2.3]{GW} only finitely many classes $d$ with nonempty moduli space have
$\la d,\omega\ra$ below any given bound, so the exponents occurring in $\tau_\omega$ have a
positive minimum.
\end{proof}

\begin{proposition}[Toric surfaces]\label{prop:toric}
Let $Y$ and $\mathcal Y$ be as in \hyperref[lem:torus]{Lemma~\ref*{lem:torus}}. Then the big orbifold quantum cohomology of $\mathcal Y$ is generically semisimple, and
so is that of the canonical stack of every surface obtained from $Y$ by successive blow-ups at
smooth points.
\end{proposition}

\begin{proof}
By \hyperref[lem:torus]{Lemma~\ref*{lem:torus}} the stack $\mathcal Y$ is the quotient of a vector space $V$ by a
torus $G$ as in \cite[Notation~1.5]{GW}, for every rational class $\omega$ in an open chamber,
and it is proper with projective coarse moduli space. The class induced by $\omega$ is ample on
$Y$, as in the proof of \hyperref[lem:pos]{Lemma~\ref*{lem:pos}}. The presentation need not be minimal, as
for $Z_6$. This is allowed in \cite{GW}, see the proof of \cite[Lemma~4.18]{GW}.

In \cite[Notation~1.1]{GW} the symplectic class $\omega$ is the base point of the formal
deformations and supplies the Novikov weights $q^{\la d,\omega\ra}$, the products being written
$\star_{\omega+\alpha}$ for a bulk deformation $\alpha$. By \cite[Corollary~4.20]{GW} the quantum
cohomology of $V\qu G$ over the universal Novikov field is semisimple at the bulk deformation
$\kappa_V^G(0)$ for generic symplectic classes $\omega\in H^2_G(V,\mathbb Q)$. This bulk
deformation is the class $\tau_\omega$ of \hyperref[lem:pos]{Lemma~\ref*{lem:pos}}, and the product is the one of
\cite[Theorem~1.15]{GW}, written there at the point $\kappa_V^G(\omega)$. Two conditions on
$\omega$ are involved. The first is that $\omega$ lies in the chamber of
\hyperref[lem:torus]{Lemma~\ref*{lem:torus}}(iii). The second is the genericity required for semisimplicity, namely
that the critical points of the potential are stage-wise non-degenerate
\cite[Lemma~4.14]{GW}. By its proof, which rests on \cite[Proposition~4.5]{GW}, the classes
excluded by the second condition lie in a finite union of proper affine subspaces, so the open
chamber contains rational classes satisfying both. For such a class, \hyperref[lem:pos]{Lemma~\ref*{lem:pos}} shows that the coordinates of
$\tau_\omega$ have positive valuation, so \hyperref[lem:special]{Lemma~\ref*{lem:special}} applies and the discriminant
of the quantum product of $\mathcal Y$ is nonzero in $F_{\mathcal Y}$. Since $Y$ is rational, the
$(p,p)$-part is everything. The last assertion is \hyperref[thm:main]{Theorem~\ref*{thm:main}}.
\end{proof}

\begin{corollary}
The big orbifold quantum cohomology of the canonical stack of every $X\in X_{k,d}$ with
$k\in\{3,6\}$ is generically semisimple.
\end{corollary}

\begin{proof}
The surfaces $Z_3$ and $Z_6$ are toric (\hyperref[ex:Z36]{Example~\ref*{ex:Z36}}), and $X$ is obtained from $Z_k$ by
blow-ups at smooth points.
\end{proof}

\begin{remark}
\hyperref[lem:special]{Lemma~\ref*{lem:special}} extends to bulk points of the form $\tau=\tau_0+\tau_+$ with
$\tau_0\in H^2(X,\C)$ and $\tau_+$ of positive valuation, the product at such a point being
defined by the structure constants $\sum_\beta e^{\tau_0\cdot\beta}c_\beta(\tau_+)\,q^{\omega\cdot\beta}$,
which converge because $e^{\tau_0\cdot\beta}$ lies in $\C^*$. This is the product at $\tau_0+\tau_+$ in
the usual sense: by the divisor equation an insertion of $\tau_0$ in a class $\beta\ne0$ is the
factor $\tau_0\cdot\beta$, and degree-zero invariants with at least four markings and an
insertion of $\tau_0$ vanish. The substitution $q^\beta\mapsto e^{\tau_0\cdot\beta}q^\beta$ is an
automorphism of $F_\cX$, with inverse given by $-\tau_0$, so it preserves the nonvanishing of the
discriminant, and the conclusion of \hyperref[lem:special]{Lemma~\ref*{lem:special}}(ii) holds for such points. This
covers the reading of the point $\kappa_V^G(\omega)$ of \cite[Theorem~1.15]{GW} as the sum of the
class induced by $\omega$ and the bulk deformation $\kappa_V^G(0)$. In
\cite[Example~2.13(a)]{GW}, where the equivariant first Chern class is positive on curve
classes, $\kappa_V^G(0)$ vanishes and $\kappa_V^G(\omega)$ is the reduced symplectic class. In
general $\tau_\omega$ need not vanish, and \hyperref[lem:pos]{Lemma~\ref*{lem:pos}} is needed.
\end{remark}

\appendix
\section{A Hodge--Tate obstruction}\label{sec:necessary}

We adapt the Hodge-theoretic obstruction of Hertling--Manin--Teleman \cite{HMT} to the orbifold
quantum cohomology of canonical stacks. As in \cite{HMT}, the vanishing of odd cohomology comes
from the absence of nilpotents in a semisimple algebra \cite[Proposition~1.2]{HMT}, and the
vanishing of the off-diagonal Hodge classes from the difference of the two Hodge Euler vector
fields \cite[Theorem~1.3]{HMT}. We give the second argument over the formal coefficient field,
where the idempotents of the quantum product exist only after an algebraic extension.

We work with the full Chen--Ruan cohomology, decomposed by parity as
\[
\HCR^\bullet(\cX)=\HCR^{\mathrm{ev}}(\cX)\oplus H^{\mathrm{odd}},\qquad H^{\mathrm{odd}}=H^1(X)\oplus H^3(X),
\]
and with the ring $F^{\mathrm{ev}}_\cX$ of \hyperref[sec:setting]{Section~\ref*{sec:setting}}, whose coordinates $t$
are those of $\HCR^{\mathrm{ev}}(\cX)$. The genus-zero potential, restricted to even points,
defines a supercommutative associative product on $\HCR^\bullet(\cX)\otimes F^{\mathrm{ev}}_\cX$
with unit $1$, for which the Chen--Ruan pairing $g$ is invariant. This follows from the WDVV
equations and the string equation \cite{AGV}. The even part
$A^{\mathrm{ev}}=\HCR^{\mathrm{ev}}(\cX)\otimes F^{\mathrm{ev}}_\cX$ is the commutative algebra of
\hyperref[sec:setting]{Section~\ref*{sec:setting}}, the odd part $H^{\mathrm{odd}}\otimes F^{\mathrm{ev}}_\cX$ is a
module over it, and $g$ is symmetric on the even part and skew-symmetric on the odd part.

\begin{proposition}\label{prop:necessary}
If $A^{\mathrm{ev}}$ is generically semisimple, that is, $\disc(A^{\mathrm{ev}})\ne0$, then
$H^{\mathrm{odd}}$ vanishes and $H^2(X)$ equals $H^{1,1}(X)$. Equivalently $q(\widetilde X)=p_g(\widetilde X)=0$
for the minimal resolution $\nu\colon\widetilde X\to X$, and $\HCR^{pp}(\cX)=\HCR^\bullet(\cX)$.
\end{proposition}

\begin{proof}
Let $K$ be the fraction field of $F^{\mathrm{ev}}_\cX$ and $\overline K$ an algebraic closure. By
\hyperref[lem:disc]{Lemma~\ref*{lem:disc}}, $A^{\mathrm{ev}}\otimes\overline K=\bigoplus_i\overline Ke_i$ with
orthogonal idempotents $e_i$.

We first show that the odd cohomology vanishes. Suppose $\theta\in H^{\mathrm{odd}}$ is nonzero
and choose
$\theta'\in H^{\mathrm{odd}}$ with $g(\theta,\theta')=1$. The even element
$\theta\circ\theta'\in A^{\mathrm{ev}}$ is nonzero, since
$g(\theta\circ\theta',1)=g(\theta,\theta')=1$. Its square vanishes: by supercommutativity and
associativity
$(\theta\circ\theta')\circ(\theta\circ\theta')=-(\theta\circ\theta)\circ(\theta'\circ\theta')$,
and $\theta\circ\theta$ vanishes, again by supercommutativity. So $A^{\mathrm{ev}}$ contains a nonzero
nilpotent element, which remains nonzero and nilpotent in $A^{\mathrm{ev}}\otimes\overline K$.
This contradicts semisimplicity.

It remains to show that $H^{2,0}(X)$ vanishes. An element $X=\sum_aX^aT_a$ of
$A^{\mathrm{ev}}\otimes\overline K$ is
regarded as the vector field $\sum_aX^a\partial_a$, where $\partial_a=\partial/\partial t^a$. For
this the derivations $\partial_a$ of $K$ have to be extended to $\overline K$: in characteristic
$0$ a derivation of a field extends uniquely to any algebraic extension, and the extensions
still commute, because their commutators are derivations of $\overline K$ extending $0$. Vector
fields then act on $\overline K$ and have a Lie bracket, with $[T_a,T_b]=0$.

Choose the basis $T_a$ of $\HCR^{\mathrm{ev}}(\cX)$ of pure
Hodge types $(p_a,q_a)$, put $w_a:=p_a-q_a\in\{0,\pm2\}$, and let
\[
W:=\sum_aw_at^aT_a
\]
be the difference of the two Hodge gradings, viewed as a vector field. We claim that $W$ is an
infinitesimal symmetry of the quantum product:
\begin{equation}\label{eq:Wsym}
[W,X\circ Y]=[W,X]\circ Y+X\circ[W,Y]\qquad\text{for all vector fields }X,Y .
\end{equation}
Indeed, by \hyperref[lem:pp]{Lemma~\ref*{lem:pp}}(i) every monomial of the potential $\Phi$ has total weight $0$,
so $W(\Phi)$ vanishes, and $g^{ec}$ is nonzero only if $w_e+w_c$ is zero. Since
$W\partial_a=\partial_aW-w_a\partial_a$ as operators, the structure constants
$c_{ab}^c=\sum_e\Phi_{abe}g^{ec}$ satisfy
\[
W(c_{ab}^c)=(w_c-w_a-w_b)\,c_{ab}^c .
\]
As $[W,T_a]=-w_aT_a$, this is \eqref{eq:Wsym} for $X=T_a$, $Y=T_b$. The difference of the two
sides of \eqref{eq:Wsym} is $\overline K$-bilinear in $X$ and $Y$, so \eqref{eq:Wsym} holds in
general.

The idempotents are preserved by $W$. Indeed, applying \eqref{eq:Wsym} to $e_i\circ e_i=e_i$
gives
$[W,e_i]=2e_i\circ[W,e_i]$, that is,
\[
(1-2e_i)\circ[W,e_i]=0,\qquad\text{hence}\qquad[W,e_i]=0,
\]
because $(1-2e_i)^2=1$.

The idempotent vector fields of a semisimple Frobenius manifold
commute, by the integrability identity of Hertling and Manin \cite{HM,Manin}. Since here the
$e_i$ exist only over $\overline K$, we verify this in the formal setting. For a vector field
$X$ put
\[
P_X(Y,Z):=[X,Y\circ Z]-[X,Y]\circ Z-Y\circ[X,Z],
\]
which is $\overline K$-bilinear in $Y$ and $Z$, and
$\Delta(X,Y):=P_{X\circ Y}-X\circ P_Y-Y\circ P_X$. For $f\in\overline K$ one checks
\[
P_{fX}(Z,U)=fP_X(Z,U)-(Z\circ U)(f)\,X+Z(f)\,X\circ U+U(f)\,X\circ Z,
\]
and the correction terms cancel in $\Delta$, so $\Delta$ is $\overline K$-bilinear in $X$ and
$Y$. On the flat basis $\Delta(T_a,T_b)$ vanishes, because
$\partial_dc_{ab}^c=\sum_e\Phi_{abde}g^{ec}$ is symmetric in $a,b,d$ and $\circ$ is associative.
This is the computation of \cite{HM}. Hence $\Delta$ is zero. Taking $X=Y=e_i$ gives
$P_{e_i}=2e_i\circ P_{e_i}$, so $P_{e_i}$ vanishes, and then
$0=P_{e_i}(e_j,e_j)=(1-2e_j)\circ[e_i,e_j]$, so $[e_i,e_j]$ vanishes.

Finally, write $W=\sum_jc_je_j$ with $c_j\in\overline K$. Since the $e_j$ commute with
$e_i$,
\[
0=[W,e_i]=-\sum_je_i(c_j)\,e_j,
\]
so $e_i(c_j)$ vanishes for all $i,j$. The $e_i$ form a basis of the vector fields over $\overline K$,
so each $\partial_a$ is a combination of them and $\partial_a(c_j)$ vanishes for all $a$ and $j$. The
characteristic polynomial $\chi(\lambda)=\prod_j(\lambda-c_j)$ of multiplication by $W$ has
coefficients in $F^{\mathrm{ev}}_\cX$, and these are annihilated by every $\partial_a$, so they
do not depend on $t$. On the other hand the matrix of multiplication by $W$ is
$\sum_aw_at^a(T_a\circ)$, which vanishes modulo the ideal $I$ generated by the $t^a$ with
$w_a\ne0$, so $\chi(\lambda)$ is congruent to $\lambda^N$ modulo $I$. An element of $F^{\mathrm{ev}}_\cX$
which is independent of $t$ and lies in $I$ is zero. Hence $\chi(\lambda)$ equals $\lambda^N$, all $c_j$
vanish, and $W$ is zero. Therefore there is no basis element with $w_a\ne0$, that is,
$H^{2,0}(X)=H^{0,2}(X)=0$. The reformulations are \hyperref[prop:ht]{Proposition~\ref*{prop:ht}}.
\end{proof}

\section*{Funding}
This research was supported by FAPERJ (Funda\c{c}\~ao Carlos Chagas Filho de Amparo \`a
Pesquisa do Estado do Rio de Janeiro) through the Bolsa Nota 10 doctoral scholarship program,
Chamada FAPERJ N\textsuperscript{o} 01/2025, Processo SEI-260003/001060/2025.

\section*{Declaration of generative AI and AI-assisted technologies in the writing process}
During the preparation of this work, the author used Claude (Anthropic) and ChatGPT (OpenAI)
to assist with the development and checking of the arguments, the literature search, language
editing, organization, and manuscript formatting. After using these tools, the author reviewed
and edited the content as needed and takes full responsibility for the content of the
publication.

\printbibliography

\end{document}